\pdfoutput=1
\documentclass[11pt]{amsart}
\usepackage[margin=1.08in]{geometry}
\usepackage{amssymb,amsmath,mathtools,mathrsfs,booktabs,enumitem,array,longtable}
\usepackage[dvipsnames]{xcolor}
\usepackage{microtype,tikz}
\usetikzlibrary{arrows.meta,patterns}
\usepackage[colorlinks,citecolor=black,linkcolor=black,urlcolor=black,bookmarks=true]{hyperref}
\setlist{itemsep=1pt,topsep=3pt}
\newtheorem{theorem}{Theorem}[section]
\newtheorem{proposition}[theorem]{Proposition}
\newtheorem{lemma}[theorem]{Lemma}
\newtheorem{corollary}[theorem]{Corollary}
\newtheorem*{thmA}{Theorem A}
\newtheorem*{thmB}{Theorem B}
\newtheorem*{corC}{Corollary C}
\numberwithin{equation}{section}
\theoremstyle{definition}
\newtheorem{definition}[theorem]{Definition}
\theoremstyle{remark}
\newtheorem{remark}[theorem]{Remark}

\newcommand{\RR}{\mathbb R}
\newcommand{\CC}{\mathbb C}
\newcommand{\ZZ}{\mathbb Z}
\newcommand{\D}{\mathbb D}

\newcommand{\ee}{\mathrm e}
\newcommand{\iu}{\mathrm i}
\newcommand{\HB}{H_{\mathrm{Bose}}}
\newcommand{\nB}{\mathsf n}
\newcommand{\Ddes}{\mathsf D_n}
\newcommand{\Rdes}{R^{\mathrm{des}}}
\newcommand{\Rbar}{R^{\mathrm{bar}}}

\newcommand{\cc}{\mathsf c}
\newcommand{\Cf}{\mathfrak C}
\newcommand{\bl}{\boldsymbol\lambda}
\newcommand{\tr}{\operatorname{tr}}
\newcommand{\Val}{\operatorname{Val}}
\newcommand{\Def}{\operatorname{Def}}
\newcommand{\sech}{\operatorname{sech}}
\newcommand{\csch}{\operatorname{csch}}
\newcommand{\dist}{\operatorname{dist}}
\newcommand{\Harm}{\mathrm{Harm}}

\newcommand{\mm}{\mathfrak m}

\newcommand{\Ov}{\mathcal O}
\newcommand{\Lap}{\Delta_{\mathbb S}}

\newcommand{\Qd}{\mathcal Q}
\newcommand{\Wc}{\mathcal W}
\newcommand{\End}{\operatorname{End}}

\newcommand{\Ad}{\operatorname{Ad}}
\newcommand{\triv}{\mathbf 1}

\title[The linear programming exponent of spherical designs]
{The Linear Programming Exponent of Spherical Designs}
\author{Andrew Salmon}
\address{Independent researcher}
\date{December 1, 2026}

\newcommand{\HS}{\mathrm{HS}}
\newcommand{\Ent}{\operatorname{Ent}}
\newcommand{\diag}{\operatorname{diag}}

\newcommand{\Eng}{\mathcal E}
\newcommand{\avg}[1]{\left\langle #1\right\rangle_\kappa}
\newcommand{\slope}{\mathfrak s}
\newcommand{\level}{\mathcal R}
\newcommand{\gradvar}{\eta}
\newcommand{\hod}{\mathfrak w}

\hypersetup{pdftitle={The linear programming exponent of spherical designs},pdfauthor={Andrew Salmon}}
\begin{document}
\begin{abstract}
We prove that the linear programming lower bound for spherical designs of strength $k$ in dimension $n$, with $k/n\to\iota>0$, has exponent
$\min_{\ell>0}[\ln\sum_{r\ge0}\exp(-\ell r(r+1)/2)+\ell\iota(1+\iota)/2]$.
The convergence is locally uniform in $\iota$.
The exponent has an explicit expression in complete elliptic integrals and exceeds the exponents of the polynomial bound and Yudin's bound at every positive strength ratio.
It agrees with the linear programming exponent for spherical codes at the corresponding elliptic parameter.
The result determines the exponential rate of the program introduced by Delsarte, Goethals and Seidel.
\end{abstract}
\maketitle
\setcounter{tocdepth}{1}
\tableofcontents

\section{Introduction}\label{sec:intro}

A spherical design replaces integration on a sphere by averaging over finitely many points. Its strength is the degree up to which this replacement is exact. How many points does this require when the strength and the dimension grow together? We determine the exponential rate of the linear programming lower bound for this question. This is a slightly nontraditional regime in which to study linear programming bounds for spherical designs, which are usually studied in fixed dimension or at fixed strength. However, it is one that yields answers exactly parallel to the case of spherical codes.

Write $S^{n-1}$ for the unit sphere in $\RR^n$, with its rotation-invariant probability measure $\sigma$. A finite nonempty set $X\subset S^{n-1}$ is a \emph{spherical design of strength $k$} if
\[
 \frac1{|X|}\sum_{x\in X}p(x)=\int_{S^{n-1}}p\,d\sigma
 \qquad(\deg p\le k).
\]
Positive weights give a cubature formula: one replaces $|X|^{-1}$ by numbers $\omega_x>0$ whose sum is one. Every cardinality bound in this paper also bounds the number of distinct nodes of such a formula.

The program of Delsarte, Goethals and Seidel \cite{DGS} uses a nonnegative function of the inner product of two points. Its harmonic coefficients above the strength must be nonpositive. Let $P_j$ be the degree-$j$ zonal spherical polynomial, normalized by $P_j(1)=1$. Section~\ref{sec:harmonics} gives its normalization and orthogonality. The program is
\begin{equation}\label{eq:design-program}
 \Ddes(k)=\sup_f\frac{f(1)}{f_0},\qquad
 \begin{cases}
 f=\sum_{j\ge0}f_jP_j\ge0\text{ on }[-1,1],\\
 \sum_j|f_j|<\infty,\quad f_0>0,\\
 f_j\le0\quad(j>k).
 \end{cases}
\end{equation}
Every spherical design of strength $k$ has at least $\Ddes(k)$ points.

The answer involves the triangular numbers $r(r+1)/2$. Their partition function is
\begin{equation}\label{eq:partition}
 Z(\ell)=\sum_{r\ge0}\exp\bigl(-\ell r(r+1)/2\bigr),\qquad \ell>0.
\end{equation}
For $\iota>0$ define
\begin{equation}\label{eq:rate}
 \Rdes(\iota)=\min_{\ell>0}
 \left[\ln Z(\ell)+\frac{\iota(1+\iota)}2\ell\right].
\end{equation}
All logarithms in the paper are natural.

\begin{thmA}
If $k_n/n\to\iota>0$, then
\[
 \lim_{n\to\infty}\frac1n\ln\Ddes(k_n)=\Rdes(\iota).
\]
The convergence is locally uniform in the strength ratio.
\end{thmA}

Here local uniformity means that, for every compact interval $I\subset(0,\infty)$,
\[
 \sup_{k/n\in I}
 \left|\frac1n\ln\Ddes(k)-\Rdes(k/n)\right|\longrightarrow0.
\]
The minimum in \eqref{eq:rate} is unique; write $\ell(\iota)$ for the minimizing $\ell$. Let $p_\ell$ be the probability law on $\{0,1,2,\ldots\}$ proportional to $\exp(-\ell r(r+1)/2)$. Then $\ell(\iota)$ is determined by
\[
 \sum_{r\ge0}\frac{r(r+1)}2\,p_{\ell(\iota)}(r)=\frac{\iota(1+\iota)}2.
\]
The minimum is the entropy of $p_{\ell(\iota)}$.

There is also an elliptic expression. For $0<\kappa<1$ let
\[
 K=\int_0^{\pi/2}\frac{d\theta}{\sqrt{1-\kappa^2\sin^2\theta}},
 \qquad
 E=\int_0^{\pi/2}\sqrt{1-\kappa^2\sin^2\theta}\,d\theta.
\]
Write $\kappa'=\sqrt{1-\kappa^2}$ for the complementary modulus. We use $K'=K(\kappa')$ for the complete integral at that modulus. Put
\begin{equation}\label{eq:elliptic-parameters}
 \begin{aligned}
 \iota(\kappa)&=\frac{\sqrt{K(2E-\kappa'^2K)}}\pi-\frac12,\\
 \level(\kappa)&=\frac12\ln\frac K\pi+\frac14\ln\kappa
       +\frac{K'(2E-\kappa'^2K)}{2\pi}.
 \end{aligned}
\end{equation}

\begin{thmB}
The map $\kappa\mapsto\iota(\kappa)$ is an increasing bijection from $(0,1)$ to $(0,\infty)$. At corresponding parameters,
\[
 \Rdes(\iota(\kappa))=\level(\kappa),\qquad
 \ell(\iota(\kappa))=\frac{\pi K'}K,
 \qquad
 \frac{d\Rdes}{d\iota}=\left(\iota+\frac12\right)\ell(\iota).
\]
\end{thmB}

The function $\level(\kappa)$ is the same one that appears in the rate of the Delsarte bound for spherical codes, proved in \cite{DR}. Moreover, we will see that the techniques of the proof are almost entirely parallel to that case.

The polynomial bound of \cite{DGS} has exponent $\HB(\iota/2)$, where
\begin{equation}\label{eq:bose-entropy}
 \HB(v)=(1+v)\ln(1+v)-v\ln v,\qquad \HB(0)=0.
\end{equation}
Yudin's bound \cite{Yudin97} has exponent $\ln(1+2\iota)$. Eidelstein and Samorodnitsky \cite{ES10} place Yudin's construction in a general theory of Dirichlet eigenvalues on symmetric spaces. On the other side, the inequality $f_j\le h_jf_0$ gives the upper bound $\HB(\iota)$ (Proposition~\ref{prop:dimension-bounds}). Samorodnitsky \cite{Sam04} improves that upper bound to
$\tfrac12[\ln(1+2\iota)+\HB(\iota)]$, the mean of Yudin's exponent and the coefficient bound. For spherical codes, the same paper and technique gives a lower bound for the linear programming exponent as the mean of the Levenshtein and Shannon exponents.

\begin{corC}
For every $\iota>0$,
\[
 \Rdes(\iota)>\max\{\HB(\iota/2),\ln(1+2\iota)\}.
\]
As $\iota\downarrow0$,
\[
 \Rdes(\iota)-\HB(\iota/2)
 =\frac{\iota^2}{2}\left(\ln\frac2\iota-\frac12\right)
       +O\bigl(\iota^3\ln(1/\iota)\bigr).
\]
As $\iota\to\infty$,
\[
 \Rdes(\iota)-\ln(1+2\iota)
 =\frac12\ln\frac{\pi\ee}{8}
 -2\exp\left(-\frac{\pi^2(1+2\iota)^2}{2}\right)(1+o(1)).
\]
\end{corC}

Finite improvements of the polynomial bound, and nonexistence results for designs near it, appear in \cite{BBD99,BDN99,NN03}. The existence theorem of \cite{BRV13} concerns increasing strength in fixed dimension. The limit here first fixes a positive ratio $k/n$.

We will use a moving-state bound for a finite lower bound, just as a moving-subspace bound was used for the upper bound in \cite[Chapter~2]{TenCh}. To derive asymptotics for the lower bound, we will use a law of large numbers for the Howe dual pair $(O(n),\mathfrak{sp}_{2N})$ \cite{LLN}, which plays the same role that the Keyl--Werner theorem \cite{KW01} plays in the case of binary codes \cite{HR}. We then solve the corresponding optimization problem by applying the Markov--Krein correspondence, following \cite{DR}. For the upper bound, we will use logarithmic potential theory in very much the same way that logarithmic potential theory is used in \cite{DR} for the lower bound for the linear program for spherical codes. One notable difference is that our obstacle problem involves a thick obstacle, whereas the spherical code case involves a thin obstacle. Additionally, a different set of coordinate changes is involved, which leads to some technical complications: we change coordinates across a Joukowski map and then use the inverse of a gradient. A similar potential-theoretic argument determines the optimal slope of the spinless modular bootstrap at large central charge \cite{Cla26}. There, the normalized logarithm of a functional is subharmonic in a complexified dimension, and the maximum principle bounds it by an explicit harmonic function.

In the setting of binary codes, Alrabiah and Guruswami \cite{AG26} introduced a pretty good criterion to produce coding bounds based on the Holevo information and decoding error of classical--quantum channels. Later, in \cite{DR}, we showed that similar quantities, in a bosonic setting, govern the asymptotics of the Delsarte program for spherical coding upper bounds. Here, we show that Holevo information also appears in connection with the asymptotics of the Delsarte program for spherical design lower bounds.

Sections~\ref{sec:harmonics}--\ref{sec:confinement} develop design auxiliaries, moving states, and compression to sets of $H$-types. Sections~\ref{sec:gaussian}--\ref{sec:lattice} construct and evaluate the lower bounds. Sections~\ref{sec:transform}--\ref{sec:solution} develop and solve the obstacle problem. Section~\ref{sec:consequences} identifies the exponent, compares it with earlier bounds, and matches the code and design parameters.

\section*{Use of generative AI}
The first draft of this article was developed with Opus~5.5, following the writing of \cite{DR}, with the aim of giving an illustration of the theory implicit in that article and in the preceding article \cite{HR}. There is a general technique via a complex Legendre transform that could be used to give closed-form solutions of certain obstacle problems in the complex plane in terms of abelian integrals; however, we were not able to generate a concise and elegant exposition of this. The present exposition was rewritten with Codex. Codex and Claude Code were also used extensively in the course of reorganizing the initial draft.
\section{Harmonic moments and positive auxiliaries}\label{sec:harmonics}

The introduction posed the cardinality problem through a linear program. We first explain why harmonic moments give that program.

\subsection{The harmonic decomposition}

A homogeneous polynomial of degree $j$ on $\RR^n$ is harmonic if its Euclidean Laplacian is zero. Let $\Harm_j$ be the space of its restrictions to $S^{n-1}$. Restrictions of all polynomials of degree at most $k$ form the orthogonal sum
\[
 \bigoplus_{j=0}^k\Harm_j.
\]
The constant functions are $\Harm_0$. The space $\Harm_j$ is an irreducible representation of $SO(n)$. Its dimension is
\begin{equation}\label{eq:harmonic-dimension}
 h_j=\binom{n+j-1}{j}-\binom{n+j-3}{j-2},
\end{equation}
where a binomial coefficient with negative lower index is zero.

Choose an orthonormal basis $Y_{j,1},\ldots,Y_{j,h_j}$ in $L^2(\sigma)$. The reproducing kernel of $\Harm_j$ is
\[
 K_j(x,y)=\sum_{m=1}^{h_j}\overline{Y_{j,m}(x)}Y_{j,m}(y).
\]
It does not depend on the basis. Rotation invariance makes it a function of $\langle x,y\rangle$. Its diagonal is constant, and integrating that diagonal gives $h_j$.

\begin{definition}
The normalized zonal polynomial $P_j$ is defined by
\[
 K_j(x,y)=h_jP_j(\langle x,y\rangle).
\]
\end{definition}

The matrices $(K_j(x_r,x_s))_{r,s}$ are positive semidefinite, and $K_j(x,x)=h_j$. The Cauchy--Schwarz inequality for the reproducing kernel therefore gives $|P_j(t)|\le1$. In Gegenbauer notation,
\[
 \alpha_n=\frac{n-2}{2},\qquad
 P_j(t)=\frac{C_j^{\alpha_n}(t)}{C_j^{\alpha_n}(1)}.
\]
These normalizations agree with \cite{DGS}. We use $n\ge3$ throughout.

Let $\nu_n$ be the distribution of the inner product of two independent uniform points of $S^{n-1}$. Its density is
\begin{equation}\label{eq:inner-product-law}
 d\nu_n(t)=\frac{\Gamma(n/2)}{\sqrt\pi\,\Gamma((n-1)/2)}
 (1-t^2)^{(n-3)/2}\,dt.
\end{equation}
Orthogonality of the spaces $\Harm_j$ gives
\[
 \int_{-1}^1P_j(t)P_m(t)\,d\nu_n(t)=\frac{\delta_{jm}}{h_j}.
\]
Consequently the coefficient of a function $f$ is $f_j=h_j\int fP_j\,d\nu_n$. The constant coefficient is its integral, $f_0=\int f\,d\nu_n$.

\subsection{Moments of a weighted set}

Normalize the weights of a finite set $X$ by $\sum_x\omega_x=1$. The vector of averages of an orthonormal basis of $\Harm_j$ has a squared norm independent of the basis. Divided by $h_j$, that squared norm is the degree-$j$ moment
\begin{equation}\label{eq:moment}
 m_j(X,\omega)=\sum_{x,y\in X}\omega_x\omega_yP_j(\langle x,y\rangle).
\end{equation}

\begin{lemma}\label{lem:moments}
One has $m_j\ge0$ and $m_0=1$. A weighted set is a cubature formula of degree $k$ if and only if $m_j=0$ for $1\le j\le k$.
\end{lemma}
\begin{proof}
The definition of $P_j$ through $K_j$ writes $h_jm_j$ as
$\sum_m|\sum_x\omega_xY_{j,m}(x)|^2$. It vanishes exactly when every harmonic of degree $j$ has weighted average zero. The harmonic decomposition gives the equivalence.
\end{proof}

Thus a design of strength $k$ has $m_1=\cdots=m_k=0$. The remaining moments are unknown, but their signs are known. The program \eqref{eq:design-program} uses this information: its coefficients $f_j$ with $j>k$ pair with the unknown moments $m_j\ge0$ and are nonpositive.

The moments can also be assembled into one positive measure. Define the two-point distribution of the weighted set by
\[
 \alpha_{X,\omega}=\sum_{x,y\in X}\omega_x\omega_y
                         \delta_{\langle x,y\rangle}.
\]
It is a probability measure on $[-1,1]$. Its integral against $P_j$ is $m_j$. Its atom at one has mass $\sum_x\omega_x^2$, because distinct unit vectors have inner product strictly below one.

For a design of strength $k$ the two-point distribution is a feasible point of the dual program: a probability measure $\alpha$ on $[-1,1]$ with $\int P_j\,d\alpha=0$ for $1\le j\le k$ and $\int P_j\,d\alpha\ge0$ for $j>k$. Every auxiliary $f$ gives $f(1)\,\alpha(\{1\})\le\int f\,d\alpha\le f_0$ for such $\alpha$, which is the proof of Proposition~\ref{prop:spherical-dgs} below. Not every feasible $\alpha$ is the two-point distribution of a point set, so $\Ddes(k)$ is the value of a relaxation of the design problem.

\begin{definition}\label{def:auxiliary}
A \emph{design auxiliary of strength $k$} is a function satisfying the three conditions in \eqref{eq:design-program}. Its value is $f(1)/f_0$.
\end{definition}

\begin{remark}
The program constrains both sides of the harmonic expansion at once: $f$ is nonnegative pointwise, while its coefficients are nonpositive beyond degree $k$. Sign conditions imposed simultaneously on a function and on its Fourier transform are the subject of sign uncertainty principles, introduced by Bourgain, Clozel and Kahane \cite{BCK10} and connected to linear programming bounds by Cohn and Gon\c{c}alves \cite{CG19}. Gon\c{c}alves, Oliveira e Silva and Ramos \cite{GOR23} prove sign uncertainty principles for spherical harmonic and Jacobi expansions.
\end{remark}

The absolute summability condition makes the expansion uniformly convergent, since $|P_j|\le1$. In particular $f(1)=\sum_jf_j$. For continuous $f\ge0$, the condition $f_0>0$ is equivalent to $f\ne0$.

\begin{proposition}\label{prop:spherical-dgs}
Every cubature formula of degree $k$ with positive weights $\omega_x$ summing to one satisfies
\[
 \Ddes(k)\le\frac1{\sum_x\omega_x^2}\le|X|.
\]
In particular it has at least $\Ddes(k)$ distinct nodes.
\end{proposition}
\begin{proof}
For an auxiliary $f$, Lemma~\ref{lem:moments} gives
\[
 f(1)\sum_x\omega_x^2
 \le\sum_{x,y}\omega_x\omega_yf(\langle x,y\rangle)
 =f_0+\sum_{j>k}f_jm_j\le f_0.
\]
Thus $f(1)/f_0\le1/\sum_x\omega_x^2$; take the supremum over $f$. Finally $\sum_x\omega_x^2\ge1/|X|$ by the Cauchy--Schwarz inequality.
\end{proof}

A design also gives a dimension count. Let $\mathcal P_e$ be the restrictions of polynomials of degree at most $e$, with its $L^2(\sigma)$ norm. Evaluation with square-root weights defines a linear map
\[
 \operatorname{ev}_X:\mathcal P_e\longrightarrow\CC^X,
 \qquad p\longmapsto(\sqrt{\omega_x}p(x))_{x\in X}.
\]
If the cubature degree is at least $2e$, the product $\overline p q$ is integrated exactly. Thus evaluation preserves the inner product on $\mathcal P_e$. In particular it is injective, which forces $|X|\ge\dim\mathcal P_e$. Proposition~\ref{prop:dimension-bounds} below recovers this bound from the program, with the auxiliary $(\sum_{j\le e}h_jP_j)^2$.

A different positivity condition occurs when the coefficients of a zonal function are all nonnegative. For such a function $a$, the matrix $(a(\langle x,y\rangle))_{x,y\in X}$ is positive semidefinite for every finite set $X$. This follows by adding the positive reproducing kernels degree by degree. The function itself can take negative values. Conversely a pointwise nonnegative function may have negative harmonic coefficients.

\subsection{Dimension and spectral scale}

The design program of the previous subsection will be the primary object of study in this paper. We begin with the following immediate observations.

\begin{proposition}\label{prop:dimension-bounds}
For every $e\ge0$ and $k\ge0$,
\[
 \Ddes(2e)\ge\sum_{j\le e}h_j,
 \qquad
 \Ddes(k)\le\sum_{j\le k}h_j.
\]
\end{proposition}
\begin{proof}
For the first bound use $f=(\sum_{j\le e}h_jP_j)^2$. Its constant coefficient is $\sum_{j\le e}h_j$ and its value at one is the square of that sum. For the second, positivity gives $f_j\le h_jf_0$, hence
$f(1)\le\sum_{j\le k}f_j\le f_0\sum_{j\le k}h_j$.
\end{proof}

Stirling's formula gives $n^{-1}\ln h_{\lfloor vn\rfloor}\to\HB(v)$ for $v>0$. The sum $\sum_{j\le vn}h_j$ has the same exponential rate as $h_{\lfloor vn\rfloor}$. Thus Proposition~\ref{prop:dimension-bounds} yields the exponents $\HB(\iota/2)$ and $\HB(\iota)$ mentioned in the introduction. The odd-strength polynomial bound has the same exponent; its exact finite form is given in \cite{DGS,Lev92}.

The generator used to improve the lower bound is the positive spherical Laplacian. On zonal functions the Laplace--Beltrami operator is
\[
 \Lap=(1-t^2)\frac{d^2}{dt^2}-(n-1)t\frac d{dt}.
\]
Its harmonic eigenvalues are
\begin{equation}\label{eq:laplace-eigenvalues}
 -\Lap P_j=\cc_jP_j,\qquad \cc_j=j(j+n-2).
\end{equation}
The sequence $\cc_j$ increases strictly. Therefore applying $\cc_{k+1}+\Lap$ to a function with nonnegative harmonic coefficients makes every coefficient above $k$ nonpositive. The first degree above the strength, $k+1$, has coefficient zero.

Differentiation does not preserve nonnegative functions: $(\cc_{k+1}+\Lap)a$ need not be nonnegative when $a\ge0$. For overlaps of moving positive operators (Section~\ref{sec:moving}), this nonnegativity becomes an operator inequality.
\section{Design moments on a homogeneous space}\label{sec:homogeneous}

Section~\ref{sec:harmonics} used the positive harmonic kernels of the sphere. On a compact homogeneous space an irreducible representation can occur in $L^2(M)$ with multiplicity greater than one. Keeping these spaces gives the same cardinality argument with matrix coefficients, and supplies the setting for moving states.

\subsection{Recollections on the Fourier transform}

Let $G$ be a compact group with Haar probability measure $dg$. Let $H$ be a closed subgroup. The space $M=G/H$ has its invariant probability measure $dx$ and base point $o=H$. For each $x\in M$ choose a lift $g_x\in G$ with $g_xo=x$.

A unitary representation of $G$ will be denoted $(V,U)$. Its $H$-fixed subspace is $V^H$, and $p_V$ is the orthogonal projection onto that subspace. Write $\widehat G$ for the irreducible representations, up to equivalence. The \emph{spectrum} of $M$, whose elements we call \emph{spectral types}, is the set of representations occurring in $L^2(M)$:
\[
 \widehat G_H=\{V\in\widehat G:V^H\ne0\}.
\]
The trivial representation is denoted $\triv$. Peter--Weyl theory and Frobenius reciprocity give
\begin{equation}\label{eq:peter-weyl}
 L^2(M)\cong\widehat\bigoplus_{V\in\widehat G_H}V\otimes(V^H)^*.
\end{equation}
We refer to \cite[Chapter~5]{Fol95} for these facts. The factor $(V^H)^*$ is the multiplicity space. Its dimension need not be one.

A function of the relative position of two points is a continuous $H$-bi-invariant function on $G$. This means $f(hgh')=f(g)$ for $h,h'\in H$. It gives the kernel $f(g_x^{-1}g_y)$ on $M$. Bi-invariance makes the kernel independent of the chosen lifts. Thus an $H$-bi-invariant function is a function on $H\backslash G/H$, and as usual we identify it with the operator in $\End_G(L^2(M))$ having this kernel; convolution becomes composition.

\begin{definition}\label{def:fourier-block}
The Fourier coefficient of an $H$-bi-invariant function is
\[
 \widehat f(V)=\int_G f(g)U(g)^*\,dg.
\]
We regard it as an operator on $V^H$.
\end{definition}

Indeed averaging on the left and right by $H$ gives $\widehat f(V)=p_V\widehat f(V)p_V$. Coefficients outside $\widehat G_H$ vanish. The coefficient at the trivial representation is $\widehat f(\triv)=\int_Gf\,dg$.

For the functions used below we impose
\begin{equation}\label{eq:fourier-summable}
 \sum_{V\in\widehat G_H}(\dim V)\|\widehat f(V)\|_1<\infty,
\end{equation}
where $\|\cdot\|_1$ is the trace norm. Fourier inversion then takes the uniformly convergent form
\begin{equation}\label{eq:fourier-inversion}
 f(g)=\sum_{V\in\widehat G_H}(\dim V)
       \tr\bigl(\widehat f(V)U(g)\bigr).
\end{equation}

A function is of \emph{positive type} if each matrix $(f(g_r^{-1}g_s))_{r,s}$ is positive semidefinite. The matrix-valued Bochner theorem identifies this property with $\widehat f(V)\succeq0$ for every $V$, under \eqref{eq:fourier-summable}; see \cite[Theorem~3.3]{BGSV12}.

If $\dim V^H\le1$ for every irreducible $V$, the pair $(G,H)$ is a \emph{Gelfand pair}. Its coefficients $\widehat f(V)$ are scalars. For a Gelfand pair the design program below is a linear program; in general it is a semidefinite program. The moving-state bound of Section~\ref{sec:moving} holds also for pairs $(G,H)$ that are not Gelfand pairs.

\subsection{The design operator}

Normalize the positive weights by $\sum_x\omega_x=1$.

\begin{definition}\label{def:general-design}
The design operator at $V$ is
the linear map
\[
 \begin{aligned}
 A_V(X,\omega):V^H&\longrightarrow V,\\
 w&\longmapsto\sum_{x\in X}\omega_xU(g_x)w.
 \end{aligned}
\]
Its extension by zero on $(V^H)^\perp$ is $\sum_x\omega_xU(g_x)p_V$.
For $\mathcal Z\subset\widehat G_H\setminus\{\triv\}$, the pair $(X,\omega)$ is a \emph{$\mathcal Z$-design} if $A_V(X,\omega)=0$ for every $V\in\mathcal Z$.
\end{definition}

The lift does not matter because $U(h)p_V=p_V$. A matrix coefficient $x\mapsto\langle v,U(g_x)w\rangle$, with $w\in V^H$, has weighted average $\langle v,A_V(X,\omega)w\rangle$. Thus the definition says exactly that the weighted average vanishes on the summands of \eqref{eq:peter-weyl} with $V\in\mathcal Z$.

The positive operator $A_V^*A_V$ replaces the scalar moment $m_j$ of Section~\ref{sec:harmonics}.

\begin{definition}\label{def:general-program}
The design program on $M$ is
\[
 \mathsf D_M(\mathcal Z)=\sup_f\frac{f(1_G)}{\widehat f(\triv)},
 \qquad
 \begin{cases}
 f\ge0,\quad \widehat f(\triv)>0,\\
 \widehat f(V)\preceq0\quad
   (V\notin\mathcal Z\cup\{\triv\}),
 \end{cases}
\]
over real continuous $H$-bi-invariant functions satisfying \eqref{eq:fourier-summable}.
\end{definition}

The operators $A_V$ with $V\in\mathcal Z$ vanish, so their coefficients need no restriction.

\begin{lemma}\label{lem:general-sum}
For any function in Definition~\ref{def:general-program},
\[
 \sum_{x,y}\omega_x\omega_yf(g_x^{-1}g_y)
 =\sum_V(\dim V)\tr\bigl(\widehat f(V)A_V^*A_V\bigr).
\]
\end{lemma}
\begin{proof}
By \eqref{eq:fourier-inversion} and $\widehat f(V)=p_V\widehat f(V)p_V$,
\[
 \begin{aligned}
 \sum_{x,y}\omega_x\omega_yf(g_x^{-1}g_y)
 &=\sum_V(\dim V)\tr\Bigl(\widehat f(V)\Bigl(\sum_x\omega_xU(g_x)p_V\Bigr)^{\!*}\Bigl(\sum_y\omega_yU(g_y)p_V\Bigr)\Bigr)\\
 &=\sum_V(\dim V)\tr\bigl(\widehat f(V)A_V^*A_V\bigr).
 \end{aligned}
\]
\end{proof}

\begin{theorem}\label{thm:general-dgs}
Every $\mathcal Z$-design $(X,\omega)$ has at least $\mathsf D_M(\mathcal Z)$ distinct nodes.
\end{theorem}
\begin{proof}
In Lemma~\ref{lem:general-sum} the terms with $V\in\mathcal Z$ vanish. Every other nonconstant term is nonpositive. The left side is at least $f(1_G)\sum_x\omega_x^2$. Thus
$f(1_G)\sum_x\omega_x^2\le\widehat f(\triv)$, and $\sum_x\omega_x^2\ge1/|X|$.
\end{proof}

The above argument is standard and generalizes Delsarte's original argument. Arbitrary sets $\mathcal Z$ of degrees already occur in Delsarte's $T$-designs \cite{Del73}. Harmonic-index designs on spheres \cite{DS89,ZBBKY17}, designs on Grassmannians \cite{KO20}, and designs on compact groups \cite{BNOZ} fit the same moment definition.

For instance take $H=\{1_G\}$. Then $M=G$ and $V^H=V$. A design condition becomes $\sum_x\omega_xU(x)=0$ for $V\in\mathcal Z$. The design operator is $\sum_x\omega_xU(x)$. For a nonabelian group, an irreducible representation can have dimension greater than one, so this homogeneous space is generally not a Gelfand pair.

At the other extreme, a finite abelian group has one-dimensional irreducible characters. Its design operator is the ordinary Fourier sum of a weighted set. The design condition asks that certain Fourier sums vanish. The program then maximizes $f(1_G)/\widehat f(\triv)$ over $f\ge0$ with $\widehat f(\chi)\le0$ at the nontrivial characters $\chi\notin\mathcal Z$.

\subsection{Spheres and finite spaces}

For $M=S^{n-1}$ take $G=SO(n)$ and $H=SO(n-1)$, the stabilizer of a base point $o$, with $n\ge3$. Then $H$ acts transitively on each slice $\{x\in S^{n-1}:\langle o,x\rangle=s\}$, $-1\le s\le1$. Hence the map
\begin{equation}\label{eq:zonal-bijection}
 C([-1,1])\to C(H\backslash G/H),\qquad
 f\mapsto\check f,\quad \check f(g)=f(\langle o,go\rangle),
\end{equation}
is a bijection. Its inverse evaluates at the rotations $g_s$ in a fixed plane through $o$ with $\langle o,g_so\rangle=s$, which depend continuously on $s$. Thus every continuous $H$-bi-invariant function on $G$ is $\check f$ for a unique $f\in C([-1,1])$. The spectral types are exactly $\Harm_j$. Their $H$-fixed subspaces are the one-dimensional zonal lines. The definition of $P_j$ therefore identifies
\begin{equation}\label{eq:spherical-block}
 \widehat {\check f}(\Harm_j)=\frac{f_j}{h_j}p_{\Harm_j}.
\end{equation}
The summability condition is $\sum_j|f_j|<\infty$. For the set $\mathcal Z$ of types $\Harm_1,\ldots,\Harm_k$ the bijection \eqref{eq:zonal-bijection} matches the two programs term by term, and
\[
 \mathsf D_{S^{n-1}}(\{\Harm_1,\ldots,\Harm_k\})=\Ddes(k).
\]
Thus Theorem~\ref{thm:general-dgs} includes Proposition~\ref{prop:spherical-dgs}.

On the Hamming space $\{0,\ldots,q-1\}^n$, the symmetry group is $S_q\wr S_n$ and the point stabilizer is $S_{q-1}\wr S_n$. The degree-$j$ summand is spanned by products of $j$ mean-zero single-coordinate functions. Taking $\mathcal Z$ to be the degrees $1,\ldots,k$ gives the orthogonal-array condition of strength $k$. On the Johnson space of $w$-element subsets of an $n$-element set, the pair is $(S_n,S_w\times S_{n-w})$. The spectral types have shapes $(n-j,j)$, for $0\le j\le\min(w,n-w)$. Taking $\mathcal Z$ to be those with $1\le j\le k$ gives the usual block-design condition, with $k$ in that range. Both are Gelfand pairs \cite{Del73}.
\section{Moving states and the moving-state bound}\label{sec:moving}

Section~\ref{sec:homogeneous} established the design bound from two positivity conditions. We now produce kernels with both conditions from operators.

\subsection{The trace contraction}

Fix a finite-dimensional unitary representation $(V,U)$ of $G$. It may be reducible. Give $\End V$ the Hilbert--Schmidt inner product $\langle S,T\rangle=\tr(S^*T)$. The commutant $\End_H(V)$ consists of the operators commuting with $U(h)$ for all $h\in H$.

An operator $S\in\End_H(V)$ determines a field of operators on $M$:
\begin{equation}\label{eq:operator-field}
 S_x=U(g_x)S\,U(g_x)^*.
\end{equation}
This is well defined because changing a lift multiplies it on the right by an element of $H$.

\begin{definition}\label{def:contraction-new}
The trace contraction is the bilinear map
\[
 \begin{gathered}
 \mathcal K_V:\End_H(V)\times\End_H(V)\to\End_G\bigl(L^2(M)\bigr),\\
 \bigl(\mathcal K_V(S,T)F\bigr)(x)=\int_M\tr(S_xT_y)\,F(y)\,dy.
 \end{gathered}
\]
Its kernel is $\tr(S_xT_y)=\mathcal K_V(S,T)(g_x^{-1}g_y)$, where $\mathcal K_V(S,T)(g)=\tr(SU(g)TU(g)^*)$ is an $H$-bi-invariant function on $G$. The operator commutes with $G$ because $\tr(S_{gx}T_{gy})=\tr(S_xT_y)$.
\end{definition}

The function is a matrix coefficient of the conjugation representation on $\End V\cong V\otimes V^*$. Its Fourier support is therefore finite. In particular it satisfies \eqref{eq:fourier-summable}.

\begin{lemma}\label{lem:two-positive}
If $S,T\succeq0$, then $\mathcal K_V(S,T)\ge0$ pointwise. If $S$ is Hermitian, then $\mathcal K_V(S,S)$ is of positive type.
\end{lemma}
\begin{proof}
The trace of a product of positive operators is nonnegative. For the second assertion,
\[
 \sum_{r,s}\overline{z_r}z_s\tr(S_{x_r}S_{x_s})
 =\left\|\sum_sz_sS_{x_s}\right\|_{\HS}^2\ge0.
\]
\end{proof}

Define the averaging map
\[
 \mathcal P_G:\End(V)\to\End_G(V),\qquad
 S\mapsto\int_GU(g)SU(g)^*\,dg.
\]
It is the orthogonal projection onto $\End_G(V)$ for the Hilbert--Schmidt inner product, and it preserves trace and positivity. If $V$ is irreducible, Schur's lemma gives $\mathcal P_G(S)=(\tr S/\dim V)I$.

\begin{lemma}\label{lem:kernel-values}
The diagonal and mean of $\mathcal K_V(S,T)$ are
\[
 \mathcal K_V(S,T)(1_G)=\tr(ST),\qquad
 \widehat{\mathcal K_V(S,T)}(\triv)
 =\tr\bigl(\mathcal P_G(S)\mathcal P_G(T)\bigr).
\]
\end{lemma}
\begin{proof}
The first formula is the definition. For the second,
\[
 \widehat{\mathcal K_V(S,T)}(\triv)=\int_G\tr\bigl(SU(g)TU(g)^*\bigr)\,dg=\tr\bigl(S\,\mathcal P_G(T)\bigr)=\tr\bigl(\mathcal P_G(S)\,\mathcal P_G(T)\bigr).
\]
\end{proof}

A state on $V$ is a nonzero positive semidefinite operator. Unlike the usual convention, we do not normalize states to trace one; the bounds below are unchanged when $\rho$ is scaled. We use states $\rho\in\End_H(V)$, so that the moving state $\rho_x$ is defined.

\begin{definition}\label{def:overlap-new}
The \emph{overlap} of a state $\rho\in\End_H(V)$ is $\Ov_\rho=\mathcal K_V(\rho,\rho)$, with kernel $\tr(\rho_x\rho_y)$.
\end{definition}

By Lemma~\ref{lem:two-positive} the overlap is pointwise nonnegative and of positive type. Its mean is $\|\mathcal P_G\rho\|_{\HS}^2>0$, since averaging preserves the trace.

For an irreducible representation of dimension $d$, normalize $\tr\rho=1$. The overlap mean is then $1/d$, independent of the state, and the diagonal is $\tr\rho^2$, so the ratio of diagonal to mean is $d\tr\rho^2$. A rank-one state gives ratio $d$. The maximally mixed state $I/d$ gives ratio one. More generally the normalized projection onto an $r$-dimensional subspace gives ratio $d/r$.

\subsection{Compatible generators}

The moving-state bound needs one operation acting on both sides of the trace contraction: on operators, where it can be compared with a state, and on functions, where it multiplies each Fourier coefficient by a scalar.

\begin{definition}\label{def:compatible}
A \emph{compatible generator} is a linear map $\mathsf L$ on $\End_H(V)$, together with a linear map, also written $\mathsf L$, on $H$-bi-invariant functions with finite Fourier support, such that
\begin{enumerate}[label=\textup{(\alph*)}]
\item $\mathsf L$ is self-adjoint on $\End_H(V)$ and commutes with $S\mapsto S^*$;
\item $\mathsf L\,\mathcal K_V(S,T)=\mathcal K_V(\mathsf LS,T)$ for $S,T\in\End_H(V)$;
\item $\widehat{\mathsf LF}(W)=\cc_W\widehat F(W)$ for real numbers $\cc_W$, with $\cc_\triv=0$.
\end{enumerate}
\end{definition}

\emph{Casimir generator.} Let $G$ be a compact Lie group with an $\Ad(G)$-invariant inner product on its Lie algebra, $Z_r$ an orthonormal basis and $Y_r=dU(Z_r)$. Put
\begin{equation}\label{eq:operator-generator}
 (\mathsf L F)(g)=-\sum_r\left.\frac{d^2}{dt^2}\right|_{t=0}F(g\exp(tZ_r)),
 \qquad
 \mathsf L(S)=-\sum_r[Y_r,[Y_r,S]].
\end{equation}
For a unitary representation $\pi$ of $G$, the Casimir operator
\[
\Omega_\pi=-\sum_r d\pi(Z_r)^2=\sum_rd\pi(Z_r)^*d\pi(Z_r)
\]
is positive and commutes with $\pi(G)$, since $\sum_rZ_r\otimes Z_r$ is $\Ad(G)$-invariant. On an irreducible $W$ it is a scalar $\cc_W\ge0$ by Schur's lemma. The operator $\mathsf L$ is the Casimir operator of the conjugation representation of $G$ on $\End V$.

\begin{lemma}\label{lem:generator-new}
The Casimir generator is compatible, with $\cc_W$ the Casimir eigenvalue. It commutes with conjugation by $U(G)$, and $\langle S,\mathsf LS\rangle=\sum_r\|[Y_r,S]\|_{\HS}^2$.
\end{lemma}
\begin{proof}
As a Casimir operator, $\mathsf L$ is self-adjoint, has the stated form and commutes with conjugation by $U(G)$; hence it preserves $\End_H(V)$. Since $Y_r^*=-Y_r$, $[Y_r,S]^*=[Y_r,S^*]$, which gives (a).
For (b),
$\mathcal K_V(S,T)(g\exp(tZ_r))=\mathcal K_V(S,\ee^{tY_r}T\ee^{-tY_r})(g)$; differentiating twice gives $\mathsf L\,\mathcal K_V(S,T)=\mathcal K_V(S,\mathsf LT)$. Since $\mathsf L$ is self-adjoint on all of $\End V$, commutes with $S\mapsto S^*$, and commutes with conjugation by $U(g)$,
\[
 \begin{aligned}
 \mathcal K_V(S,\mathsf LT)(g)
 &=\langle S^*,\mathsf L(U(g)TU(g)^*)\rangle\\
 &=\langle (\mathsf LS)^*,U(g)TU(g)^*\rangle
 =\mathcal K_V(\mathsf LS,T)(g).
 \end{aligned}
\]
For (c), substituting $g\mapsto g\exp(-tZ_r)$ in $\widehat F(W)=\int_GF(g)U_W(g)^*\,dg$ shows that right translation by $\exp(tZ_r)$ multiplies $\widehat F(W)$ on the left by $U_W(\exp tZ_r)$. Differentiating twice gives $\widehat{\mathsf LF}(W)=\Omega_W\widehat F(W)$.
\end{proof}

\emph{Jump generator.} Finite groups may use a jump law instead of the Casimir. Let $\varkappa$ be a finite positive $H$-bi-invariant measure on $G$ with $\varkappa(E^{-1})=\varkappa(E)$ and total mass $m_\varkappa$. Assume that every Fourier coefficient $\widehat\varkappa(W)=\int_GU(g)^*\,d\varkappa(g)$ is a multiple of the identity on $W^H$, and define $\cc_W$ by
\begin{equation}\label{eq:central-jump}
 \widehat\varkappa(W)=(m_\varkappa-\cc_W)p_W.
\end{equation}
For a Gelfand pair this holds automatically, since every $W^H$ has dimension at most one. Put
\[
 \mathsf L(S)=m_\varkappa S-\int_GU(g)SU(g)^*\,d\varkappa(g),
 \qquad
 \mathsf L F=m_\varkappa F-\varkappa*F,
\]
where $(\varkappa*F)(g)=\int_G F(h^{-1}g)\,d\varkappa(h)$.

\begin{lemma}\label{lem:jump-new}
The jump generator is compatible, and
\begin{equation}\label{eq:jump-form}
 \langle S,\mathsf L S\rangle
 =\frac12\int_G\|S-U(g)SU(g)^*\|_{\HS}^2\,d\varkappa(g).
\end{equation}
\end{lemma}
\begin{proof}
Left $H$-invariance of $\varkappa$ makes $\int_GU(g)SU(g)^*\,d\varkappa(g)$ commute with $U(H)$ for every $S\in\End V$; hence $\mathsf L$ preserves $\End_H(V)$. The adjoint of conjugation by $U(g)$ is conjugation by $U(g^{-1})$, so symmetry of $\varkappa$ gives (a); expanding the square in \eqref{eq:jump-form} gives the form. For (b),
$\mathcal K_V(U(h)SU(h)^*,T)(g)=\mathcal K_V(S,T)(h^{-1}g)$; integrating against $\varkappa$ gives $\mathcal K_V(\mathsf LS,T)=\mathsf L\,\mathcal K_V(S,T)$. For (c), substituting $g\mapsto hg$ gives $\widehat{\varkappa*F}(W)=\widehat F(W)\widehat\varkappa(W)$; since $\widehat F(W)=\widehat F(W)p_W$, \eqref{eq:central-jump} gives the multiplier $\cc_W$, and $\cc_\triv=0$.
\end{proof}

\subsection{The moving-state bound}

Fix $\mathcal Z\subset\widehat G_H\setminus\{\triv\}$.

\begin{theorem}[moving states]\label{thm:moving-new}
Let $\mathsf L$ be a compatible generator, $\rho\in\End_H(V)$ a state, and $\cc>0$ a number with $\cc\le\cc_W$ for every $W\notin\mathcal Z\cup\{\triv\}$ such that $\widehat\Ov_\rho(W)\ne0$. If $\cc\rho\succeq\mathsf L\rho$, then
$f=(\cc-\mathsf L)\Ov_\rho$ is feasible for $\mathsf D_M(\mathcal Z)$. Its value is
\begin{equation}\label{eq:moving-value}
 \frac{f(1_G)}{\widehat f(\triv)}
 =\frac{\tr\rho^2-\langle\rho,\mathsf L\rho\rangle/\cc}
        {\|\mathcal P_G\rho\|_{\HS}^2}.
\end{equation}
\end{theorem}
\begin{proof}
By Definition~\ref{def:compatible}(b), $f=\mathcal K_V(\cc\rho-\mathsf L\rho,\rho)\ge0$.
By (c), its Fourier coefficient at $W$ is $(\cc-\cc_W)\widehat\Ov_\rho(W)$, which has the required sign. Its mean is $\cc\|\mathcal P_G\rho\|^2>0$. Lemma~\ref{lem:kernel-values} gives the value.
\end{proof}

When $V$ is irreducible, the value becomes
\begin{equation}\label{eq:moving-irreducible}
 (\dim V)\frac{\tr\rho^2}{(\tr\rho)^2}
 \left(1-\frac{\langle\rho,\mathsf L\rho\rangle}
 {\cc\tr\rho^2}\right).
\end{equation}
We remark that there is a strong similarity to the moving-subspace bound for codes \cite{HR}. That construction also uses a trace contraction. It enforces the correct sign of the function values, and guarantees positivity of the Fourier coefficients by a Perron--Frobenius argument. Here the design construction obtains the correct sign of the Fourier coefficients by a Fourier-side multiplication, namely the differential operator $\cc-\mathsf L$, and guarantees pointwise positivity again by a Perron--Frobenius argument (Lemma~\ref{lem:positive-ground}).
\section{Compression to sets of $H$-types}\label{sec:confinement}

Section~\ref{sec:moving} reduced construction of an auxiliary to the inequality $\cc\rho\succeq\mathsf L\rho$. A positive eigenvector of a compressed generator satisfies it whenever $\cc$ is at least the eigenvalue (Lemma~\ref{lem:escape}).

\subsection{Compression of the generator}

An irreducible representation $\mathsf u$ of $H$ occurring in $V$ is an \emph{$H$-type}. Let $p_{\mathsf u}$ be the projection onto its isotypic component. For a set $\mathscr B$ of $H$-types put
\[
 p_{\mathscr B}=\sum_{\mathsf u\in\mathscr B}p_{\mathsf u},
 \qquad
 \mathscr A_{\mathscr B}=p_{\mathscr B}\End_H(V)p_{\mathscr B}.
\]
The projection $p_{\mathscr B}$ is central in $\End_H(V)$. Hence every operator in $\End_H(V)$ is block diagonal for $p_{\mathscr B}$.

\begin{definition}\label{def:dirichlet-new}
The \emph{compressed generator} on $\mathscr B$ is the self-adjoint map
\[
 \mathsf L_{\mathscr B}(S)=p_{\mathscr B}\mathsf L(S)p_{\mathscr B}
 \quad(S\in\mathscr A_{\mathscr B}).
\]
Its smallest eigenvalue $\Lambda_{\mathscr B}$ is the \emph{Dirichlet eigenvalue} of $\mathscr B$.
\end{definition}

For nonzero $S\in\mathscr A_{\mathscr B}$, the \emph{Rayleigh quotient} is $\langle S,\mathsf LS\rangle/\|S\|_{\HS}^2$; here $\langle S,\mathsf L_{\mathscr B}S\rangle=\langle S,\mathsf LS\rangle$ because $p_{\mathscr B}S=S$. By the variational principle, $\Lambda_{\mathscr B}$ is the minimum of the Rayleigh quotient over nonzero $S\in\mathscr A_{\mathscr B}$, attained exactly at the eigenvectors for $\Lambda_{\mathscr B}$.

The term ``Dirichlet eigenvalue'' comes from the scalar case. Let $\Omega$ be a domain in a compact Riemannian manifold $M$, with Laplacian $\Delta$, and let $p_\Omega$ be multiplication by $\mathbf 1_\Omega$ on $L^2(M)$, the projection onto functions supported in $\Omega$. Compress $-\Delta$ by $p_\Omega$ in the sense of quadratic forms: restrict $\int_M|\nabla f|^2$ to the $f\in H^1(M)$ with $p_\Omega f=f$. For $\Omega$ with Lipschitz boundary these are the functions of $H^1_0(\Omega)$, so the compressed operator is the Laplacian of $\Omega$ with zero boundary values, and its eigenvalues are the Dirichlet eigenvalues of $\Omega$. Definition~\ref{def:dirichlet-new} is the same compression: on $\End_H(V)$, multiplication by the central projection $p_{\mathscr B}$ plays the role of multiplication by $\mathbf 1_\Omega$, and $\mathsf L$ that of $-\Delta$.

Both generators of Section~\ref{sec:moving} have the form
\begin{equation}\label{eq:cp-form}
 -\mathsf L(S)=\Psi(S)-\frac12\{K,S\},\qquad K=\Psi(I),
\end{equation}
where $\Psi$ is completely positive. The anticommutator is $\{K,S\}=KS+SK$. For the Casimir generator,
\[
 \Psi(S)=2\sum_rY_rSY_r^*,\qquad K=2\sum_rY_r^*Y_r.
\]
For the jump generator, $\Psi(S)=\int_GU(g)SU(g)^*\,d\varkappa(g)$, which is completely positive as an integral of unitary conjugations, and $K=\Psi(I)=m_\varkappa I$. In both cases $K$ commutes with $G$, hence with $p_{\mathscr B}$.

\begin{lemma}\label{lem:positive-ground}
If $p_{\mathscr B}\ne0$ and $\mathsf L$ has the form \eqref{eq:cp-form}, then $\mathsf L_{\mathscr B}$ has a nonzero positive eigenvector at $\Lambda_{\mathscr B}$.
\end{lemma}
\begin{proof}
The map $\mathsf L_{\mathscr B}$ commutes with adjoints.
Its lowest eigenspace therefore contains a nonzero Hermitian
operator $S$. Write $S=S_+-S_-$ for its positive and negative
parts. Both belong to $\mathscr A_{\mathscr B}$, and
$S_+S_-=0$.

Put $\mathcal E(T)=\langle T,\mathsf L_{\mathscr B}T\rangle$.
The anticommutator in \eqref{eq:cp-form} contributes zero to
$\langle S_+,\mathsf L_{\mathscr B}S_-\rangle$, since
$S_+S_-=0$. Hence
\[
 \langle S_+,\mathsf L_{\mathscr B}S_-\rangle
 =-\tr(S_+\Psi(S_-))\le0.
\]
Self-adjointness then gives
\[
 \mathcal E(|S|)
 =\mathcal E(S)-4\tr(S_+\Psi(S_-))
 \le\mathcal E(S).
\]
Since $\||S|\|_{\HS}=\|S\|_{\HS}$, the positive operator
$|S|$ also minimizes the Rayleigh quotient. It is therefore
an eigenvector at $\Lambda_{\mathscr B}$.
\end{proof}

We call such a positive eigenvector a \emph{Dirichlet state}. This is the finite-dimensional Perron principle for the positive cone; compare \cite{EHK78}.

\begin{lemma}\label{lem:escape}
If $\rho$ is a Dirichlet state, then
\[
 \cc\rho-\mathsf L\rho
 =(\cc-\Lambda_{\mathscr B})\rho
 +(I-p_{\mathscr B})\Psi(\rho)(I-p_{\mathscr B}).
\]
In particular it is positive when $\cc\ge\Lambda_{\mathscr B}$.
\end{lemma}
\begin{proof}
Put $p=p_{\mathscr B}$ and $p^\perp=I-p$. Then
\[
 p(\cc\rho-\mathsf L\rho)p=(\cc-\Lambda_{\mathscr B})\rho,\qquad
 p^\perp(\cc\rho-\mathsf L\rho)p^\perp=p^\perp\Psi(\rho)p^\perp,\qquad
 p(\cc\rho-\mathsf L\rho)p^\perp=0.
\]
The first is the eigenvalue equation. The second holds because $p^\perp\{K,\rho\}p^\perp=0$, since $K$ commutes with $p$ and $\rho=p\rho p$. The third holds because $p$ is central in $\End_H(V)$, which contains $\mathsf L\rho$.
\end{proof}

\begin{corollary}\label{cor:dirichlet-new}
Let $\rho$ be a Dirichlet state, and let $\cc$ satisfy the hypothesis of Theorem~\ref{thm:moving-new} for this $\rho$. If $\Lambda_{\mathscr B}<\cc$, then $(\cc-\mathsf L)\Ov_\rho$ is feasible for $\mathsf D_M(\mathcal Z)$, with value at least
\[
 \left(1-\frac{\Lambda_{\mathscr B}}\cc\right)
 \frac{\tr\rho^2}{\|\mathcal P_G\rho\|_{\HS}^2}.
\]
For irreducible $V$ this is at least
$\left(1-\Lambda_{\mathscr B}/\cc\right)\dim V/\dim p_{\mathscr B}V$.
\end{corollary}
\begin{proof}
By Lemma~\ref{lem:escape}, $\rho$ satisfies the hypothesis $\cc\rho\succeq\mathsf L\rho$ of Theorem~\ref{thm:moving-new}. The eigenvalue equation gives $\langle\rho,\mathsf L\rho\rangle=\Lambda_{\mathscr B}\tr\rho^2$. Finally
$(\tr\rho)^2\le(\dim p_{\mathscr B}V)\tr\rho^2$.
\end{proof}

When the restriction of an irreducible $V$ to $H$ is multiplicity free, every Hermitian operator in $\End_H(V)$ is then
$S=\sum_{\mathsf u}s_{\mathsf u}p_{\mathsf u}$ with real coefficients. Let $d_{\mathsf u}=\dim p_{\mathsf u}V$ and $\pi_{\mathsf u}=d_{\mathsf u}/\dim V$. These weights form a probability distribution on the $H$-types.

Define
\[
 q_{\mathsf u\mathsf v}
 =\frac{\tr(p_{\mathsf u}\Psi(p_{\mathsf v}))}{d_{\mathsf u}}.
\]
The coefficients are nonnegative. Self-adjointness gives detailed balance
$\pi_{\mathsf u}q_{\mathsf u\mathsf v}
=\pi_{\mathsf v}q_{\mathsf v\mathsf u}$.
On irreducible $V$, the operator $K$ in \eqref{eq:cp-form} is scalar. Since $\Psi(I)=K$, the coefficient of $\mathsf L S$ at $\mathsf u$ is
\[
 (\mathsf Ls)_{\mathsf u}
   =\sum_{\mathsf v}q_{\mathsf u\mathsf v}
                   (s_{\mathsf u}-s_{\mathsf v}).
\]
Thus $-\mathsf L$ is a reversible continuous-time Markov generator on the set of $H$-types.

Its quadratic form has the scalar expression
\[
 \frac{\langle S,\mathsf LS\rangle}{\dim V}
 =\frac12\sum_{\mathsf u,\mathsf v}
   \pi_{\mathsf u}q_{\mathsf u\mathsf v}
                  (s_{\mathsf u}-s_{\mathsf v})^2.
\]
Compression to $\mathscr B$ means extending $s$ by zero outside $\mathscr B$. Thus $\Lambda_{\mathscr B}$ is the principal eigenvalue of the chain with rates $q_{\mathsf u\mathsf v}$ killed on leaving $\mathscr B$.

In this notation the bound of Corollary~\ref{cor:dirichlet-new} is $(1-\Lambda_{\mathscr B}/\cc)/\pi(\mathscr B)$, where $\pi(\mathscr B)=\dim p_{\mathscr B}V/\dim V$.

\subsection{A dimension estimate with multiplicities}

Decompose
\[
 V=\bigoplus_{\bl} V_{\bl}\otimes\mathcal Q_{\bl},
\]
where $\mathcal Q_{\bl}$ is the multiplicity space. For $S=S_1\otimes S_2$ on $V_{\bl}\otimes\mathcal Q_{\bl}$, $\mathcal P_G(S)=(\tr S_1/\dim V_{\bl})\,I\otimes S_2$.

\begin{lemma}\label{lem:dimension-ratio}
For Hermitian $S$ supported on $p_{\mathscr B}V$,
\[
 \|\mathcal P_GS\|_{\HS}^2
 \le\left(\max_{\bl}\frac{\dim p_{\mathscr B}V_{\bl}}{\dim V_{\bl}}\right)
 \|S\|_{\HS}^2.
\]
\end{lemma}
\begin{proof}
Write $S_{\bl\bl}$ for the diagonal blocks of $S$ in the
isotypic decomposition, and put
$E_{\bl}=p_{\mathscr B}V_{\bl}$ and $r_{\bl}=\dim E_{\bl}$.
The support assumption places $S_{\bl\bl}$ on
$E_{\bl}\otimes\mathcal Q_{\bl}$. Averaging kills the
off-diagonal blocks and gives
\[
 (\mathcal P_GS)_{\bl\bl}
 =\frac{I_{V_{\bl}}}{\dim V_{\bl}}
   \otimes\tr_{V_{\bl}}S_{\bl\bl}.
\]

On $\End(E_{\bl}\otimes\mathcal Q_{\bl})$ the partial trace over $E_{\bl}$ is the Hilbert--Schmidt adjoint of $T\mapsto I_{E_{\bl}}\otimes T$. The latter map multiplies norms by $\sqrt{r_{\bl}}$, so its adjoint has norm $\sqrt{r_{\bl}}$, and
\[
 \|\tr_{V_{\bl}}S_{\bl\bl}\|_{\HS}^2
 \le r_{\bl}\|S_{\bl\bl}\|_{\HS}^2.
\]
Set $\theta=\max_{\bl}r_{\bl}/\dim V_{\bl}$. Orthogonality
of the isotypic blocks now yields
\[
 \begin{aligned}
 \|\mathcal P_GS\|_{\HS}^2
 &=\sum_{\bl}
   \frac{\|\tr_{V_{\bl}}S_{\bl\bl}\|_{\HS}^2}
        {\dim V_{\bl}}\\
 &\le\theta\sum_{\bl}\|S_{\bl\bl}\|_{\HS}^2
  \le\theta\|S\|_{\HS}^2.
 \end{aligned}
\]
\end{proof}

If the restriction $V_{\bl}|_H$ is multiplicity free, and $d_{\bl'}$ denotes the dimension of an irreducible $H$-type, then
\begin{equation}\label{eq:branch-dimension}
 \dim p_{\mathscr B}V_{\bl}\le\sum_{\bl'\in\mathscr B}d_{\bl'}.
\end{equation}
The restriction from $SO(n)$ to $SO(n-1)$ is multiplicity free, so \eqref{eq:branch-dimension} holds for every irreducible representation of $SO(n)$ with $H=SO(n-1)$.

\subsection{The spherical generator}

Fix an orthonormal basis $\mathbf f_0=o,\mathbf f_1,\ldots,\mathbf f_{n-1}$ of $\RR^n$. Let $X_{ab}$ rotate the plane spanned by $\mathbf f_a,\mathbf f_b$, with
$X_{ab}z=\mathbf f_a\langle\mathbf f_b,z\rangle-\mathbf f_b\langle\mathbf f_a,z\rangle$.
The inner product $-\tfrac12\tr(YY')$ makes these generators orthonormal. In a representation put $X_a=dU(X_{0a})$ for $a\ge1$.

For $S\in\End_H(V)$, $[dU(X_{ab}),S]=0$ when $a,b\ge1$, so the Casimir generator becomes
\begin{equation}\label{eq:sphere-generator}
 \mathsf L(S)=-\sum_{a=1}^{n-1}[X_a,[X_a,S]],
 \qquad
 \langle S,\mathsf L S\rangle=\sum_a\|[X_a,S]\|_{\HS}^2.
\end{equation}
On scalar kernels this is $-\Lap$. The threshold for strength $k$ is $\cc=\cc_{k+1}$.

\begin{theorem}[moving states on the sphere]\label{thm:sphere-moving}
Let $V$ be irreducible and $\rho\in\End_H(V)$ positive and nonzero. If
$\cc_{k+1}\rho+\sum_a[X_a,[X_a,\rho]]\succeq0$, then
\[
 \Ddes(k)\ge(\dim V)\frac{\tr\rho^2}{(\tr\rho)^2}
 \left(1-\frac{\sum_a\|[X_a,\rho]\|_{\HS}^2}
 {\cc_{k+1}\tr\rho^2}\right).
\]
\end{theorem}
\begin{proof}
This is \eqref{eq:moving-irreducible} with \eqref{eq:sphere-generator}.
\end{proof}

Let $V=\Harm_d$, and let $e$ be a unit vector fixed by $SO(n-1)$. The rank-one state $\rho=|e\rangle\langle e|$ satisfies
\[
 \sum_a[X_a,[X_a,\rho]]
 =-2\cc_d\rho+2\sum_a|X_ae\rangle\langle X_ae|.
\]
Here $-\sum_aX_a^2e=\cc_de$, because the stabilizer generators kill $e$. Thus if $2\cc_d<\cc_{k+1}$,
\begin{equation}\label{eq:single-type-new}
 \Ddes(k)\ge h_d\left(1-\frac{2\cc_d}{\cc_{k+1}}\right).
\end{equation}
This already improves the polynomial exponent, although it will not give the optimal bound.

For comparison with the scalar Dirichlet argument, replace a positive operator by a nonnegative function $\chi$ on the sphere. Its overlap is the autocorrelation
$\int\chi(\langle x,z\rangle)\chi(\langle y,z\rangle)\,d\sigma(z)$.
If $(\cc_{k+1}+\Lap)\chi$ is a positive measure, applying the generator to the autocorrelation gives a design auxiliary. The positive Dirichlet eigenfunction of a spherical cap gives the construction of \cite{ES10}; an appropriate truncated zonal polynomial gives Yudin's bound \cite{Yudin97,Lyu09}.

\subsection{A scalar cap state}

Put $j=k+1\ge2$. Let $\xi$ be the largest zero of $P_j'$. The last critical point of $P_j$ is a negative minimum. Thus $P_j(\xi)<0$, and $P_j$ increases from that point to its value one at the endpoint. Define the cap function
\[
 \chi(t)=\bigl(P_j(t)-P_j(\xi)\bigr)\mathbf1_{[\xi,1]}(t).
\]
It is nonnegative. Both its value and its first derivative match zero at the lower cap boundary.

\begin{lemma}\label{lem:cap-sign}
The cap function satisfies
\[
 (\cc_j+\Lap)\chi=-\cc_jP_j(\xi)\mathbf1_{[\xi,1]}\ge0,
 \qquad
 \int_\xi^1P_j(t)\,d\nu_n(t)=0.
\]
\end{lemma}
\begin{proof}
Inside the cap, use $\Lap P_j=-\cc_jP_j$; outside it, both sides vanish. The matching first derivative eliminates a singular boundary term. For the integral identity, let $c_n$ be the normalizing constant in \eqref{eq:inner-product-law} and write $\Lap h=(1-t^2)^{-(n-3)/2}\frac{d}{dt}\bigl[(1-t^2)^{(n-1)/2}h'\bigr]$. Then
\[
 \cc_j\int_\xi^1P_j\,d\nu_n=-\int_\xi^1\Lap P_j\,d\nu_n=c_n(1-\xi^2)^{(n-1)/2}P_j'(\xi)=0.
\]
\end{proof}

Autocorrelation of $\chi$ has nonnegative harmonic coefficients. Applying $\cc_j+\Lap$ makes the coefficients above $k$ nonpositive, exactly as for a moving state. Pointwise positivity follows by moving $\cc_j+\Lap$ onto one factor of the autocorrelation and using Lemma~\ref{lem:cap-sign}.

\begin{proposition}\label{prop:yudin-cap}
The auxiliary $f=(\cc_j+\Lap)(\chi\star\chi)$, where
\[
(\chi\star\chi)(\langle x,y\rangle)=\int\chi(\langle x,z\rangle)\chi(\langle y,z\rangle)\,d\sigma(z),
\]
has value $1/\nu_n([\xi,1])$.
\end{proposition}
\begin{proof}
Write $a=\int\chi\,d\nu_n=-P_j(\xi)\nu_n([\xi,1])$. The mean of the auxiliary is $\cc_ja^2$. Its diagonal is
$\int\chi(\cc_j+\Lap)\chi\,d\nu_n=-\cc_jP_j(\xi)a$.
Their ratio is the asserted reciprocal cap measure.
\end{proof}

If $k/n\to\iota>0$, then $\xi\to2\sqrt{\iota(1+\iota)}/(1+2\iota)$, by \cite[(7)]{Sam04} in dimension $n+2$, since $P_j'$ is a multiple of the Jacobi polynomial of degree $k$ with parameters $((n-1)/2,(n-1)/2)$. As $\nu_n([\xi,1])=(1-\xi^2)^{n/2+o(n)}$, the value has exponent $-\tfrac12\ln(1-\xi^2)=\ln(1+2\iota)$. The same zero asymptotic in \cite[Proposition~1.2]{Sam04}, where $P_\ell(1)/\|P_\ell\|_2$ is $h_\ell^{1/2}$ up to polynomial factors, gives Samorodnitsky's upper exponent $\tfrac12[\ln(1+2\iota)+\HB(\iota)]$.

The cap function belongs to the first Sobolev space. The absolute sum of the auxiliary's coefficients is bounded by its $\cc_j$-weighted squared norm plus its Dirichlet energy. Thus $\sum_j|f_j|<\infty$.
\section{Gaussian states and concentration of types}\label{sec:gaussian}

Section~\ref{sec:confinement} converted a small Dirichlet eigenvalue into a dimension ratio. We now construct a test operator for that eigenvalue.

\subsection{Rows of orthogonal representations}

Fix $N\ge1$ independently of $n$. For $n>2N+2$ we use the tensor representations of $SO(n)$ with highest weights
$\bl=(\lambda_1\ge\cdots\ge\lambda_N\ge0)$, padded by zero rows. Let $V_{\bl}$ denote such a representation. Its restriction to $SO(n-1)$ is multiplicity free. The weights $\bl'$ occurring there interlace:
\begin{equation}\label{eq:orthogonal-branching}
 \lambda_1\ge\lambda'_1\ge\lambda_2\ge\lambda'_2\ge\cdots
 \ge\lambda_N\ge\lambda'_N\ge0.
\end{equation}
This is the orthogonal branching rule \cite[Theorems~8.1.3--8.1.4]{GW09}. The condition $n>2N+2$ avoids the last-coordinate sign convention for even orthogonal groups.

The Casimir eigenvalue on $V_{\bl}$ is
\begin{equation}\label{eq:casimir-rows}
 \cc_{\bl}=\sum_{i=1}^N\lambda_i(\lambda_i+n-2i).
\end{equation}
For a single row, $\cc_{(j)}=\cc_j$ is the degree-$j$ eigenvalue \eqref{eq:laplace-eigenvalues}. In particular, rows bounded by a constant times $n$ have Casimir eigenvalue $O(n^2)$. Let $\Omega_{SO(n)}$ and $\Omega_{SO(n-1)}$ denote the Casimir operators of a representation of $SO(n)$ and of its restriction to $SO(n-1)$, the stabilizer of the first coordinate. The operators $X_a$ of \eqref{eq:sphere-generator} satisfy
\[
 -\sum_aX_a^2
 =\Omega_{SO(n)}-\Omega_{SO(n-1)}
 \preceq\Omega_{SO(n)}.
\]

\begin{lemma}\label{lem:row-entropy}
For fixed $N$ and $C$, uniformly over $\lambda_1\le Cn$,
\[
 \frac1n\ln\dim V_{\bl}
 =\sum_{i=1}^N\HB(\lambda_i/n)+O\left(\frac{\ln n}{n}\right).
\]
The analogous formula holds for the $SO(n-1)$-types.
\end{lemma}
\begin{proof}
Write $n=2m+\epsilon$ with $\epsilon\in\{0,1\}$. In Weyl's dimension formula \cite[Theorem~7.1.9]{GW09}, a pair $i<j\le N$ contributes $\frac{(\lambda_i-\lambda_j+j-i)(\lambda_i+\lambda_j+n-i-j)}{(j-i)(n-i-j)}$, and for odd $n$ each $i\le N$ contributes $(\lambda_i+m-i+\frac12)/(m-i+\frac12)$; these factors lie between $1$ and a fixed power of $n$. For fixed $i\le N$ the pairs $(i,j)$ with $N<j\le m$ contribute
\[
 \prod_{j=N+1}^m\frac{(\lambda_i+j-i)(\lambda_i+n-i-j)}{(j-i)(n-i-j)}=\prod_{h\in\mathcal H_i}\Bigl(1+\frac{\lambda_i}h\Bigr),
\]
where $\mathcal H_i$ consists of $N+1-i,\ldots,n-N-1-i$, with $m-i$ repeated when $n$ is even. It differs from $\{1,\ldots,n\}$ in at most $3N+2$ elements, and each factor lies in $[1,1+Cn]$. Hence $\ln\dim V_{\bl}=\sum_{i\le N}\ln\binom{n+\lambda_i}n+O(\ln n)$ uniformly for $\lambda_1\le Cn$, including coincident and zero rows. Finally $(n+\lambda+1)^{-1}\ee^{n\HB(\lambda/n)}\le\binom{n+\lambda}n\le\ee^{n\HB(\lambda/n)}$ for every $\lambda\ge0$. The same computation applies to $SO(n-1)$.
\end{proof}

\subsection{The Gaussian test state $\sigma_n$}

The test operator is the square root of a state on a Fock space of polynomials in an $n\times N$ array of variables $z_{ar}$. The rotation group acts on the index $a$, and the symplectic Lie algebra $\mathfrak{sp}_{2N}$ of Howe duality acts on the index $r$. Our state repeats one thermal state in all $n$ factors and displaces it in the factor $a=0$.

\begin{definition}\label{def:fock-new}
Let $m\ge1$, and give the complex polynomials in variables $w_1,\ldots,w_m$ the inner product in which distinct monomials are orthogonal and $\|w^\beta\|^2=\beta!$. The \emph{Fock space} $\mathfrak F(\CC^m)$ is the Hilbert completion of this inner product space. On polynomials, the \emph{annihilation operators} $c_j=\partial_{w_j}$ and the \emph{creation operators} $c_j^*$, multiplication by $w_j$, are adjoint to each other and satisfy $[c_j,c_k^*]=\delta_{jk}I$.
\end{definition}

The inner product is that of $L^2(\CC^m,\pi^{-m}\ee^{-|w|^2}dw)$, so it is invariant under unitary linear substitutions of the variables. Put $\mathfrak F_n=\mathfrak F(\CC^n\otimes\CC^N)$, with variables $z_{ar}$ for $0\le a<n$ and $1\le r\le N$, and annihilation operators $c_{ar}$. Monomials factor, so $\mathfrak F_n$ is the Hilbert tensor product of the $n$ spaces $\mathfrak F(\CC^N)$ in the variables $z_a=(z_{a1},\ldots,z_{aN})$. We call these the \emph{factors} of $\mathfrak F_n$ and write $c_r$ for the annihilation operators of a single factor.

Let $SO(n)$ act on $\CC^n\otimes\CC^N$ through the index $a$. By the invariance of the inner product, $(gF)(z)=F(g^{-1}z)$ defines a unitary representation of $SO(n)$ on $\mathfrak F_n$; we write $g$ also for the operator $F\mapsto gF$. The polynomials of total degree at most $m$ form a finite-dimensional invariant subspace $\mathfrak F_{n,\le m}$, on which the action can be differentiated. For the rotation $X_{0a}$ in \eqref{eq:sphere-generator}, the chain rule gives the operator by which $X_{0a}$ acts:
\begin{equation}\label{eq:beam-generator}
 X_a=\frac{d}{dt}\Big|_{t=0}\exp(tX_{0a})=\sum_{r=1}^N(c_{0r}^*c_{ar}-c_{ar}^*c_{0r}).
\end{equation}

\begin{definition}\label{def:thermal}
In $\mathfrak F(\CC)$, write $|m\rangle=w^m/\sqrt{m!}$ for the orthonormal basis of monomials. The \emph{thermal state} of mean occupation $b>0$ is
\begin{equation}\label{eq:thermal-law}
 \tau_b=\frac1{1+b}\sum_{m\ge0}\left(\frac b{1+b}\right)^m|m\rangle\langle m|.
\end{equation}
Let $\mathbf B$ be a real symmetric positive definite $N\times N$ matrix with eigenvalues $b_1\ge\cdots\ge b_N>0$. The thermal state $\tau_{\mathbf B}$ on $\mathfrak F(\CC^N)$ is the tensor product of the states $\tau_{b_r}$ in variables forming an orthonormal eigenbasis of $\mathbf B$.
\end{definition}

The entropy of $\tau_b$ is $\HB(b)$. The state $\tau_{\mathbf B}$ satisfies
\[
 \tr(\tau_{\mathbf B}c_r^*c_s)=\mathbf B_{rs},\qquad
 \tr(\tau_{\mathbf B}c_rc_s)=0.
\]
By the formula for $\tau_{\mathbf B}$ below, $\tau_{\mathbf B}$ does not depend on the choice of eigenbasis.

Since $\tau_b$ is proportional to $(b/(1+b))^{c^*c}$, the thermal state is $\tau_{\mathbf B}\propto\exp(-\sum_{r,s}\mathbf M_{rs}c_r^*c_s)$ with $\mathbf M=\ln(I+\mathbf B^{-1})$. Hence
\begin{equation}\label{eq:thermal-product}
 \tau_{\mathbf B}^{\otimes n}\propto\exp\Bigl(-\sum_{r,s}\mathbf M_{rs}\sum_ac_{ar}^*c_{as}\Bigr),
\end{equation}
and each sum $\sum_ac_{ar}^*c_{as}$ is invariant under orthogonal substitutions in the index $a$. Thus $\tau_{\mathbf B}^{\otimes n}$ commutes with $SO(n)$, and $\tau_{\mathbf B}^{\otimes(n-1)}$, on the factors $a\ge1$, commutes with $SO(n-1)$.

Fix a nonzero displacement vector $\mathbf d\in\RR^N$, and let
\[
 D=\exp\Bigl(\sqrt n\sum_r\mathbf d_r(c_{0r}^*-c_{0r})\Bigr).
\]
This unitary acts in the factor $0$ and satisfies $D^*c_{0r}D=c_{0r}+\sqrt n\,\mathbf d_r$.

\begin{definition}\label{def:gaussian-state-new}
The Gaussian test state is
\[
 \sigma_n=D\,\tau_{\mathbf B}^{\otimes n}D^*
 =\bigl(D\tau_{\mathbf B}D^*\bigr)\otimes\tau_{\mathbf B}^{\otimes(n-1)}.
\]
Write $R_n=\sigma_n^{1/2}$.
\end{definition}

The test state has trace one, so $\|R_n\|_{\HS}=1$. It commutes with $SO(n-1)$, since $SO(n-1)$ fixes the factor $0$ and commutes with $\tau_{\mathbf B}^{\otimes(n-1)}$.

\subsection{The energy of $R_n$}

For a Hilbert--Schmidt operator $T$ on $\mathfrak F_n$ such that each commutator $[X_a,T]$, defined on polynomials, extends to a Hilbert--Schmidt operator, put
\[
 \mathcal E(T)=\sum_{a=1}^{n-1}\|[X_a,T]\|_{\HS}^2.
\]
Otherwise put $\mathcal E(T)=\infty$. When $T$ is $SO(n-1)$-invariant and acts on a finite-dimensional invariant subspace, $\mathcal E(T)=\langle T,\mathsf LT\rangle$ by \eqref{eq:sphere-generator}. We call $\mathcal E(R_n)$ the \emph{energy} of $R_n$ and compute it in this subsection. Define the self-adjoint displacement generator on one factor by
\[
 Q=\iu\sum_r\mathbf d_r(c_r^*-c_r).
\]
The Wigner--Yanase skew information \cite{WY63} of $Q$ in the thermal state $\tau_{\mathbf B}$ is
\begin{equation}\label{eq:skew-information}
 e(\mathbf B,\mathbf d)
 =\frac12\|[Q,\tau_{\mathbf B}^{1/2}]\|_{\HS}^2,
\end{equation}
where we record the dependence on $\mathbf B$ and $\mathbf d$.

For a self-adjoint $P$ and a state $\tau$ with square root $S=\tau^{1/2}$, expanding the square gives
\begin{equation}\label{eq:skew-expansion}
 \tfrac12\|[P,S]\|_{\HS}^2=\tr(\tau P^2)-\tr(SPSP),
\end{equation}
since $\tr(SP^2S)=\tr(PS^2P)=\tr(\tau P^2)$. In the cases below $\tau$ is thermal and $P$ is linear in the $c_r$ and $c_r^*$. Since the eigenvalues of $\tau$ decay geometrically and $P$ has entries $O(\sqrt m)$, the operators $SP$, $PS$ and $SP^2S$ are trace class.

\begin{lemma}\label{lem:thermal-affinity}
Let $\tau_b$ be the thermal state on $\mathfrak F(\CC)$ and $P=\iu(c^*-c)$. Then
\[
 \tr(\tau_bP^2)=1+2b,
 \qquad
 \tr\bigl(\tau_b^{1/2}P\tau_b^{1/2}P\bigr)
 =2\sqrt{b(1+b)},
\]
and therefore $\tfrac12\|[P,\tau_b^{1/2}]\|_{\HS}^2=(\sqrt{1+b}-\sqrt b)^2$.
\end{lemma}
\begin{proof}
Expanding, $P^2=c^*c+cc^*-c^2-c^{*2}$. The state $\tau_b$ is diagonal in the basis $|m\rangle$, while $c^2$ and $c^{*2}$ change $m$ by two, so they have trace zero against $\tau_b$. Since $cc^*=c^*c+I$ and $\tr(\tau_bc^*c)=b$, the first trace is $1+2b$.

For the second, write $\tau_b=\sum_mp_m|m\rangle\langle m|$ with $p_m=(1-q)q^m$ and $q=b/(1+b)$. Since $P$ is self-adjoint,
\[
 \tr\bigl(\tau_b^{1/2}P\tau_b^{1/2}P\bigr)
 =\sum_{m,m'}\sqrt{p_mp_{m'}}\,|\langle m|P|m'\rangle|^2.
\]
The only nonzero entries are $|\langle m+1|P|m\rangle|^2=|\langle m|P|m+1\rangle|^2=m+1$. Hence the sum is
\[
 2\sum_{m\ge0}(m+1)\sqrt{p_mp_{m+1}}
 =2(1-q)\sqrt q\sum_{m\ge0}(m+1)q^m
 =\frac{2\sqrt q}{1-q}
 =2\sqrt{b(1+b)}.
\]
The last assertion follows from \eqref{eq:skew-expansion}, because $1+2b-2\sqrt{b(1+b)}=(\sqrt{1+b}-\sqrt b)^2$.
\end{proof}

\begin{lemma}\label{lem:skew-matrix}
For every real symmetric positive definite $\mathbf B$ and every $\mathbf d\in\RR^N$,
\[
 e(\mathbf B,\mathbf d)=\mathbf d^{\mathsf T}\bigl(\sqrt{I+\mathbf B}-\sqrt{\mathbf B}\bigr)^2\mathbf d.
\]
\end{lemma}
\begin{proof}
First reduce to diagonal $\mathbf B$. Let $\mathbf O$ be a real orthogonal matrix with $\mathbf O\mathbf B\mathbf O^{\mathsf T}=\diag(b_1,\ldots,b_N)$, and let $V$ be the unitary operator of the substitution $w\mapsto\mathbf O^{\mathsf T}w$ on $\mathfrak F(\CC^N)$. Then $V$ carries $\mathbf d^{\mathsf T}c$ to $(\mathbf O\mathbf d)^{\mathsf T}c$ and $\mathbf d^{\mathsf T}c^*$ to $(\mathbf O\mathbf d)^{\mathsf T}c^*$, where $c$ is the column of the $c_r$. By Definition~\ref{def:thermal}, $V$ carries $\tau_{\mathbf B}$ to $\tau_{\mathbf O\mathbf B\mathbf O^{\mathsf T}}$. Unitary conjugation preserves the Hilbert--Schmidt norm, so $e(\mathbf B,\mathbf d)=e(\mathbf O\mathbf B\mathbf O^{\mathsf T},\mathbf O\mathbf d)$. The right side of the lemma is unchanged by the same replacement. We may therefore assume that $\mathbf B=\diag(b_1,\ldots,b_N)$.

Then $S=\tau_{\mathbf B}^{1/2}=S_1\otimes\cdots\otimes S_N$ with $S_r=\tau_{b_r}^{1/2}$, and $Q=\sum_r\mathbf d_rP_r$, where $P_r$ is the operator $P$ of Lemma~\ref{lem:thermal-affinity} acting in the $r$th variable. The commutator $[P_r,S]$ is the tensor product of $[P,S_r]$ in the $r$th variable with $S_s$ in each other variable $s$. For $r\ne s$, the Hilbert--Schmidt inner product of $[P_r,S]$ and $[P_s,S]$ is therefore a product over the variables, and the term from the $r$th variable is
\[
 \langle[P,S_r],S_r\rangle_{\HS}
 =\tr\bigl((S_rP-PS_r)S_r\bigr)=0
\]
by cyclicity. Therefore the cross terms vanish, and since $\|S_s\|_{\HS}=1$,
\[
 e(\mathbf B,\mathbf d)
 =\frac12\sum_r\mathbf d_r^2\|[P,S_r]\|_{\HS}^2
 =\sum_r\mathbf d_r^2\bigl(\sqrt{1+b_r}-\sqrt{b_r}\bigr)^2
\]
by Lemma~\ref{lem:thermal-affinity}. This is the asserted quadratic form for diagonal $\mathbf B$.
\end{proof}

\begin{lemma}\label{lem:gaussian-energy}
For every $n\ge2$,
\[
 \mathcal E(R_n)=2n(n-1)\,e(\mathbf B,\mathbf d).
\]
\end{lemma}
\begin{proof}
Write $S=\tau_{\mathbf B}^{1/2}$, so that $R_n=DS^{\otimes n}D^*$. Substituting $D^*c_{0r}D=c_{0r}+\sqrt n\,\mathbf d_r$ into \eqref{eq:beam-generator}, and writing $Q_a$ for the operator $Q$ acting in the factor $a$,
\[
 D^*X_aD=X_a+\sqrt n\sum_r\mathbf d_r(c_{ar}-c_{ar}^*)=X_a+\iu\sqrt n\,Q_a.
\]
The operator $S^{\otimes n}$ is a function of $\tau_{\mathbf B}^{\otimes n}$, which is rotation invariant by \eqref{eq:thermal-product} and preserves the degree, so $[X_a,S^{\otimes n}]=0$. Conjugating by $D$ preserves the Hilbert--Schmidt norm. Hence
\[
 \|[X_a,R_n]\|_{\HS}
 =\bigl\|[X_a+\iu\sqrt n\,Q_a,S^{\otimes n}]\bigr\|_{\HS}
 =\sqrt n\,\|[Q,S]\|_{\HS}
 =\sqrt{2n\,e(\mathbf B,\mathbf d)},
\]
since $\|S\|_{\HS}=1$ in the other factors. Summing the squares over $a=1,\ldots,n-1$ proves the lemma.
\end{proof}

Compare \cite[Lemma~2.13]{HR} for the analogous identity for binary codes. The energy is of order $n^2$. This is the scale of the eigenvalue $\cc_{\lfloor\iota n\rfloor+1}$, since
\begin{equation}\label{eq:strength-energy}
 \frac{\cc_{\lfloor\iota n\rfloor+1}}{n^2}
 \longrightarrow\Cf:=\iota(1+\iota).
\end{equation}

\subsection{Second moments and symplectic eigenvalues}

\begin{definition}\label{def:second-moments}
On $\mathfrak F(\CC^N)$ the \emph{quadratures} are
\[
 q_r=\frac{c_r+c_r^*}{\sqrt2},\qquad
 p_r=\frac{c_r-c_r^*}{\sqrt2\iu},
\]
collected in the vector $\mathbf R=(q_1,\ldots,q_N,p_1,\ldots,p_N)$. They satisfy $[R_r,R_s]=\iu\mathbb J_{rs}I$ with $\mathbb J=\left(\begin{smallmatrix}0&I\\-I&0\end{smallmatrix}\right)$. For a trace-one state $\tau$ with finite second moments, the \emph{mean vector} is $\mathbf m=\tr(\tau\mathbf R)$, the \emph{covariance matrix} has entries $\tfrac12\tr(\tau\{R_r-m_r,R_s-m_s\})$, and the \emph{second-moment matrix} is the covariance plus $\mathbf m\mathbf m^{\mathsf T}$. The \emph{symplectic eigenvalues} of a positive definite real $2N\times2N$ matrix $\mathbf A$ are the positive numbers $\nu_1,\ldots,\nu_N$ for which the eigenvalues of $\mathbb J\mathbf A$ are $\pm\iu\nu_r$.
\end{definition}

\begin{lemma}\label{lem:block-symplectic}
Let $\mathbf A_1,\mathbf A_2$ be positive definite $N\times N$ matrices. The squares of the symplectic eigenvalues of $\diag(\mathbf A_1,\mathbf A_2)$ are the eigenvalues of $\mathbf A_2^{1/2}\mathbf A_1\mathbf A_2^{1/2}$.
\end{lemma}
\begin{proof}
With $\mathbf A=\diag(\mathbf A_1,\mathbf A_2)$,
\[
 \mathbb J\mathbf A=\begin{pmatrix}0&\mathbf A_2\\-\mathbf A_1&0\end{pmatrix},
 \qquad
 (\mathbb J\mathbf A)^2=-\begin{pmatrix}\mathbf A_2\mathbf A_1&0\\0&\mathbf A_1\mathbf A_2\end{pmatrix}.
\]
Both $\mathbf A_2\mathbf A_1$ and $\mathbf A_1\mathbf A_2$ are similar to the positive definite matrix $\mathbf A_2^{1/2}\mathbf A_1\mathbf A_2^{1/2}$. If $\nu^2$ is one of its eigenvalues with multiplicity $k$, then $-\nu^2$ is an eigenvalue of $(\mathbb J\mathbf A)^2$ with multiplicity $2k$. Every eigenvalue of $\mathbb J\mathbf A$ is therefore $\pm\iu\nu$ for such a $\nu$, and since $\mathbb J\mathbf A$ is real, $\iu\nu$ and $-\iu\nu$ each occur $k$ times.
\end{proof}

Put $\mathbf Q_0=\mathbf B+\tfrac12I$, and
\begin{equation}\label{eq:rank-one-data}
 \mathbf Y=\mathbf B(1+\mathbf B),\qquad
 \mathbf g=(1+2\mathbf B)^{1/2}\mathbf d.
\end{equation}
Let $x_1\ge\cdots\ge x_N$ be the eigenvalues of $\mathbf Y+\mathbf g\mathbf g^{\mathsf T}$, and define $a_i\ge0$ by $a_i(1+a_i)=x_i$. The eigenvalues of $\mathbf Y$ are $y_j=b_j(1+b_j)$.

\begin{proposition}\label{prop:second-moments}
The second moments of the Gaussian test state are as follows.
\begin{enumerate}
\item[(a)] The thermal state $\tau_{\mathbf B}$ has mean zero and second-moment matrix $\diag(\mathbf Q_0,\mathbf Q_0)$. Its symplectic eigenvalues are $b_j+\tfrac12$.
\item[(b)] The displaced state $D\tau_{\mathbf B}D^*$ has the covariance of $\tau_{\mathbf B}$ and mean $(\sqrt{2n}\,\mathbf d,0)$.
\item[(c)] The average over the $n$ factors of the second-moment matrices of $\sigma_n$ is
\[
 \mathbf M_\infty=\diag\bigl(\mathbf Q_0+2\mathbf d\mathbf d^{\mathsf T},\mathbf Q_0\bigr),
\]
independently of $n$.
\item[(d)] The symplectic eigenvalues of $\mathbf M_\infty$ are $a_i+\tfrac12$.
\end{enumerate}
\end{proposition}
\begin{proof}
(a) Since $\tau_{\mathbf B}$ commutes with the number operator, $\tr(\tau_{\mathbf B}c_r)=\tr(\tau_{\mathbf B}c_rc_s)=0$. With $\tr(\tau_{\mathbf B}c_r^*c_s)=\mathbf B_{rs}$ and $c_rc_s^*=c_s^*c_r+\delta_{rs}I$, this gives
\[
 \tfrac12\tr(\tau_{\mathbf B}\{q_r,q_s\})
 =\tfrac12\tr(\tau_{\mathbf B}\{p_r,p_s\})
 =\mathbf B_{rs}+\tfrac12\delta_{rs},
 \qquad
 \tr(\tau_{\mathbf B}\{q_r,p_s\})=0.
\]
By Lemma~\ref{lem:block-symplectic} the squared symplectic eigenvalues are the eigenvalues of $\mathbf Q_0^2$, namely $(b_j+\frac12)^2$.

(b) Since $D^*c_rD=c_r+\sqrt n\,\mathbf d_r$, the state $D\tau_{\mathbf B}D^*$ has the moments of $\tau_{\mathbf B}$ shifted by $\tr(\cdot\,q_r)=\sqrt{2n}\,\mathbf d_r$ and $\tr(\cdot\,p_r)=0$.

(c) By (a) and (b), the factor $0$ has second-moment matrix $\diag(\mathbf Q_0+2n\mathbf d\mathbf d^{\mathsf T},\mathbf Q_0)$, and each of the other $n-1$ factors has $\diag(\mathbf Q_0,\mathbf Q_0)$. Their average is $\mathbf M_\infty$.

(d) By Lemma~\ref{lem:block-symplectic}, the squared symplectic eigenvalues are the eigenvalues of
\[
 \mathbf Q_0^{1/2}(\mathbf Q_0+2\mathbf d\mathbf d^{\mathsf T})\mathbf Q_0^{1/2}
 =\mathbf Q_0^2+2\mathbf Q_0^{1/2}\mathbf d\mathbf d^{\mathsf T}\mathbf Q_0^{1/2}
 =\tfrac14I+\mathbf Y+\mathbf g\mathbf g^{\mathsf T},
\]
since $\mathbf Q_0^2=\tfrac14I+\mathbf Y$ and $\sqrt2\,\mathbf Q_0^{1/2}\mathbf d=\mathbf g$. These eigenvalues are $\tfrac14+x_i=(a_i+\tfrac12)^2$.
\end{proof}

Only one factor is displaced, but its squared mean $2n\mathbf d\mathbf d^{\mathsf T}$ is of order $n$, so it survives the average in (c). This is the reason for the scaling by $\sqrt n$ in $D$. In (d), $\tfrac14I+\mathbf Y+\mathbf g\mathbf g^{\mathsf T}$ is a rank-one perturbation of $\mathbf Q_0^2=\tfrac14I+\mathbf Y$.

\subsection{The limiting types}

For a highest weight $\bl$ of $SO(n)$ and a highest weight $\bl'$ of $SO(n-1)$, let
\[
 z_{\bl}=\dim V_{\bl}\int_{SO(n)}\overline{\chi_{\bl}(g)}\,g\,dg,
 \qquad
 p_{\bl'}=d_{\bl'}\int_{SO(n-1)}\overline{\chi_{\bl'}(h)}\,h\,dh
\]
be the orthogonal projections of $\mathfrak F_n$ onto the corresponding isotypic subspaces, where $\chi$ denotes a character. These, and $R_n$, are bounded operators on $\mathfrak F_n$. Since $\chi_{\bl}$ is a class function, $z_{\bl}$ commutes with $SO(n)$, and in particular with every $p_{\bl'}$. Since $\sigma_n$ commutes with $SO(n-1)$, so does $R_n$, and hence $R_n$ commutes with every $p_{\bl'}$. The numbers $\tr(\sigma_nz_{\bl})$ and $\tr(\sigma_np_{\bl'})$ are the distributions of $\sigma_n$ on $SO(n)$-types and on $SO(n-1)$-types.

For tensor powers of a state on a finite-dimensional space, Schur--Weyl types concentrate at its spectrum \cite{KW01}. The corresponding structure here is Howe duality.

Howe duality for $(O(n),\mathfrak{sp}_{2N})$ \cite{Howe89,Howe89b,KV78} says that the polynomial Fock space has orthogonal types with at most $N$ nonzero rows, once $n>2N$. The action of $\mathfrak{sp}_{2N}$, which commutes with $O(n)$, is spanned by
\[
 \sum_ac_{ar}^*c_{as}+\frac n2\delta_{rs},
 \qquad \sum_ac_{ar}c_{as},
 \qquad \sum_ac_{ar}^*c_{as}^*.
\]
By \cite{LLN}, the rows $\bl/n$ of a product state concentrate at the symplectic eigenvalues, minus $\tfrac12$, of its averaged second-moment matrix.

\begin{proposition}[type concentration]\label{prop:types-new}
For every fixed $\varepsilon>0$,
\[
 \tr\left(\sigma_n\sum_{|\bl/n-a|>\varepsilon}z_{\bl}\right)\to0,
 \qquad
 \tr\left(\sigma_n\sum_{|\bl'/n-b|>\varepsilon}p_{\bl'}\right)\to0.
\]
Here the norm on rows is the maximum norm.
\end{proposition}
\begin{proof}
Let $g\in SO(n)$ map $\mathbf f_0$ to $n^{-1/2}(\mathbf f_0+\cdots+\mathbf f_{n-1})$. Then $gc_{0r}g^{-1}=n^{-1/2}\sum_ac_{ar}$, so $gDg^{-1}=D_1^{\otimes n}$ with $D_1=\exp(\sum_r\mathbf d_r(c_r^*-c_r))$, and $g\sigma_ng^{-1}=(D_1\tau_{\mathbf B}D_1^*)^{\otimes n}$ by \eqref{eq:thermal-product}. Since $z_{\bl}$ commutes with $g$, the $SO(n)$-type law of $\sigma_n$ is that of $(D_1\tau_{\mathbf B}D_1^*)^{\otimes n}$. As in Proposition~\ref{prop:second-moments}(a),(b), the state $D_1\tau_{\mathbf B}D_1^*$ has finite moments, mean $(\sqrt2\,\mathbf d,0)$ and second-moment matrix $\mathbf M_\infty$. For $n>2N+2$ the $O(n)$-types occurring in $\mathfrak F_n$ have at most $N$ rows; each restricts irreducibly to $SO(n)$ with the same rows, and distinct occurring types restrict to distinct representations. So $z_{\bl}$ is the $O(n)$-isotypic projection, and \cite[Theorem~3.2(a)]{LLN} for identical sites, with Proposition~\ref{prop:second-moments}(d), gives the rows $a_i$. The group $SO(n-1)$ acts only on the factors $a\ge1$, where the state is $\tau_{\mathbf B}^{\otimes(n-1)}$; the same theorem on $n-1$ sites, with Proposition~\ref{prop:second-moments}(a) and the same identification of $O(n-1)$- and $SO(n-1)$-types, gives $\bl'/(n-1)\to b$, hence $\bl'/n\to b$.
\end{proof}

\subsection{Compressing the test operator to a type window}

We cut $R_n$ down to the type windows of Proposition~\ref{prop:types-new}. Let $\mathscr B$ be the set of $SO(n-1)$-types with $|\bl'/n-b|\le\varepsilon$, and put
\[
 z=\sum_{|\bl/n-a|\le\varepsilon}z_{\bl},\qquad
 p=\sum_{\bl'\in\mathscr B}p_{\bl'},\qquad
 S_n=pzR_nzp.
\]
This is positive and $SO(n-1)$-invariant, and it is supported in $pz\mathfrak F_n$. On $z\mathfrak F_n$ the Casimir operator $\Omega_{SO(n)}$ acts on each isotypic subspace by the scalar $\cc_{\bl}$, so it is bounded there, with norm $\omega_n=\max_{|\bl/n-a|\le\varepsilon}\cc_{\bl}=O(n^2)$ by \eqref{eq:casimir-rows}.

\begin{lemma}[Bernstein inequality on a type window]\label{lem:casimir-bound}
If $T$ is Hilbert--Schmidt and $T=zTz$, then $\mathcal E(T)\le4\omega_n\|T\|_{\HS}^2$.
\end{lemma}
\begin{proof}
The operator $\sum_aX_a^*X_a=\Omega_{SO(n)}-\Omega_{SO(n-1)}\preceq\Omega_{SO(n)}$ commutes with $z$. Hence
$\sum_a\|X_aT\|_{\HS}^2=\tr\bigl(T^*\textstyle\sum_aX_a^*X_aT\bigr)\le\omega_n\|T\|_{\HS}^2$, and likewise $\sum_a\|TX_a\|_{\HS}^2=\sum_a\|X_aT^*\|_{\HS}^2\le\omega_n\|T\|_{\HS}^2$. Since $[X_a,T]=X_aT-TX_a$ and $\|A-B\|_{\HS}^2\le2\|A\|_{\HS}^2+2\|B\|_{\HS}^2$, summing over $a$ gives $\mathcal E(T)\le4\omega_n\|T\|_{\HS}^2$.
\end{proof}

\begin{lemma}\label{lem:confining-energy}
For fixed $\varepsilon>0$,
\[
 \|S_n\|_{\HS}\to1,
 \qquad
 \mathcal E(S_n)\le2n^2e+o(n^2).
\]
\end{lemma}
\begin{proof}
Since $R_n^2=\sigma_n$, Proposition~\ref{prop:types-new} gives
\[
 \|R_n-zR_nz\|_{\HS}^2
 \le2\tr(\sigma_n(I-z))\longrightarrow0.
\]
The projections $p$ and $z$ commute, and $p$ commutes with
$R_n$. Thus
\[
 \|zR_nz-S_n\|_{\HS}^2
 \le\tr(\sigma_n(I-p))\longrightarrow0.
\]
Together with $\|R_n\|_{\HS}=1$, these estimates prove
$\|S_n\|_{\HS}\to1$.

The square root $\mathcal E^{1/2}$ is a seminorm, so it satisfies the triangle inequality.
Each $X_a$ commutes with $z$, so
$[X_a,zR_nz]=z[X_a,R_n]z$ and
$\mathcal E(zR_nz)\le\mathcal E(R_n)$.
Apply Lemma~\ref{lem:casimir-bound} to $T=zR_nz-S_n$, using $\omega_n=O(n^2)$, to obtain
$\mathcal E(zR_nz-S_n)^{1/2}=o(n)$. Consequently
\[
 \mathcal E(S_n)^{1/2}\le\mathcal E(R_n)^{1/2}+o(n).
\]
Lemma~\ref{lem:gaussian-energy} now gives the asserted
energy bound.
\end{proof}

The window, that is the set of $SO(n)$-types $|\bl/n-a|\le\varepsilon$, is a finite set, but each isotypic component in $\mathfrak F_n$ is infinite dimensional.  So we will further restrict $S_n$ to the space of polynomials of degree at most $m$, and use Rayleigh-Ritz to give an upper bound for the Dirichlet eigenvalue $\Lambda_{\mathscr{B}}$. Let $t_m$ be the orthogonal projection of $\mathfrak F_n$ onto the subspace $\mathfrak F_{n,\le m}$ of polynomials of total degree at most $m$. Rotations and the operators $X_a$ preserve degree, so $t_m$ commutes with $SO(n)$, with $z$ and $p$, and with every $X_a$. Hence $[X_a,t_mS_nt_m]=t_m[X_a,S_n]t_m$ and $\mathcal E(t_mS_nt_m)\le\mathcal E(S_n)$. As $m\to\infty$, $t_mS_nt_m\to S_n$ in Hilbert--Schmidt norm. Choosing $m=m(n)$ large, the operator $t_mS_nt_m$ on the finite-dimensional space $t_mpz\mathfrak F_n$ is positive and $SO(n-1)$-invariant and satisfies the conclusions of Lemma~\ref{lem:confining-energy}.

\begin{theorem}[Gaussian lower bound]\label{thm:gaussian-lower}
If $2e(\mathbf B,\mathbf d)<\Cf$, then
\[
 \liminf_{n\to\infty}\frac1n\ln\Ddes(\lfloor\iota n\rfloor)
 \ge\sum_i\HB(a_i)-\sum_j\HB(b_j).
\]
\end{theorem}
\begin{proof}
Lemma~\ref{lem:confining-energy}, applied to $t_mS_nt_m$, gives
$\Lambda_{\mathscr B}\le2n^2e+o(n^2)$. By \eqref{eq:strength-energy}, $1-\Lambda_{\mathscr B}/\cc_{k+1}\ge\frac12(1-2e/\Cf)>0$ for large $n$. Corollary~\ref{cor:dirichlet-new} and Lemma~\ref{lem:dimension-ratio} bound the value from below by a ratio involving $\dim p_{\mathscr B}V_{\bl}$. The restriction of $V_{\bl}$ to $SO(n-1)$ is multiplicity free, so each $SO(n-1)$-type occurs in it at most once, and \eqref{eq:branch-dimension} gives
\[
 \Ddes(k)\ge\frac12\Bigl(1-\frac{2e}{\Cf}\Bigr)
 \frac{\min_{|\bl/n-a|\le\varepsilon}\dim V_{\bl}}
 {\sum_{\bl'\in\mathscr B}d_{\bl'}}.
\]
The window $\mathscr B$ has polynomially many types. By Lemma~\ref{lem:row-entropy} the logarithm of the last ratio is at least $n\bigl(\sum_i\HB(a_i)-\sum_j\HB(b_j)-\delta(\varepsilon)\bigr)-O(\ln n)$ with $\delta(\varepsilon)\to0$; letting $\varepsilon\downarrow0$ completes the proof.
\end{proof}

\subsection{Two distributions on the same types}

Fix an irreducible representation $V_{\bl}$ and an $SO(n-1)$-type $\bl'$ occurring in it. Let $v$ be a uniformly distributed unit vector in $V_{\bl}$. The average of the rank-one projections $|v\rangle\langle v|$ is $I/\dim V_{\bl}$, so
\[
 \mathbb E\|p_{\bl'}v\|^2
 =\mathbb E\tr\bigl(p_{\bl'}|v\rangle\langle v|\bigr)
 =\frac{\dim p_{\bl'}V_{\bl}}{\dim V_{\bl}}
 =\frac{d_{\bl'}}{\dim V_{\bl}},
\]
since $\bl'$ occurs in $V_{\bl}$ exactly once. Summing over $\mathscr B$, the ratio $\dim p_{\mathscr B}V_{\bl}/\dim V_{\bl}$ in Lemma~\ref{lem:dimension-ratio} is $\mathbb E\|p_{\mathscr B}v\|^2$.

If $\bl/n\to a$ and $\bl'/n\to b$, Lemma~\ref{lem:row-entropy} gives
\[
 -\frac1n\ln\frac{d_{\bl'}}{\dim V_{\bl}}
 \longrightarrow\sum_i\HB(a_i)-\sum_j\HB(b_j).
\]
Thus a positive entropy difference makes $\mathbb E\|p_{\bl'}v\|^2$ exponentially small. Summing over a window with only polynomially many types, $\mathbb E\|p_{\mathscr B}v\|^2$ remains exponentially small.

Under $\sigma_n$ the window behaves differently: by Proposition~\ref{prop:types-new}, $\tr(\sigma_np)\to1$ and $\tr(\sigma_nz)\to1$, and since $p$ and $z$ commute, $\tr(\sigma_npz)\to1$. This gap between the two masses of $\mathscr B$ is the dimension ratio in Theorem~\ref{thm:gaussian-lower}.

\subsection{The entropy interpretation}

As for codes \cite{AG26,DR}, the entropy difference in Theorem~\ref{thm:gaussian-lower} is the Holevo information of a Gaussian classical--quantum channel. On one factor, displace $\tau_{\mathbf B}$ by a real parameter $t$:
\[
 \tau_t=\ee^{-\iu tQ}\tau_{\mathbf B}\ee^{\iu tQ}.
\]
Take $t$ to be standard Gaussian and write $\overline\tau$ for the average output. The entropy of each output equals $\Ent(\tau_{\mathbf B})$, where $\Ent(\tau)=-\tr(\tau\ln\tau)$. The Holevo information of this ensemble is
\[
 \operatorname{Hol}(\mathbf B,\mathbf d)
 =\Ent(\overline\tau)-\Ent(\tau_{\mathbf B}).
\]

The state $\overline\tau$ is Gaussian: its characteristic function is the average of those of the Gaussian states $\tau_t$ against the Gaussian law of $t$, which is again Gaussian. With the quadratures of Definition~\ref{def:second-moments}, its covariance is
\[
 \diag\bigl(\mathbf B+\tfrac12I+2\mathbf d\mathbf d^{\mathsf T},
                 \mathbf B+\tfrac12I\bigr).
\]
This is $\mathbf M_\infty$, so its symplectic eigenvalues are $a_i+\tfrac12$ by Proposition~\ref{prop:second-moments}(d). In our quadrature normalization the vacuum covariance is $I/2$; the reference \cite[Section~II.C]{WPGP12} uses twice this covariance. Its Gaussian entropy formula therefore gives
\begin{equation}\label{eq:holevo-rows}
 \operatorname{Hol}(\mathbf B,\mathbf d)=\sum_i\HB(a_i)-\sum_j\HB(b_j).
\end{equation}
Thus Theorem~\ref{thm:gaussian-lower} is the bound $\liminf n^{-1}\ln\Ddes\ge\operatorname{Hol}$ under an upper bound on the skew information.
\section{Interlacing spectra and positive measures}\label{sec:measures}

Section~\ref{sec:gaussian} obtained a lower bound from analyzing the asymptotics of a moving state construction in the case of the moving state being given by a thermal matrix and a displacement. This section can be summarized by the diagram
\[
 (\mathbf Y,\mathbf g)\longmapsto(x;y)\longmapsto\mm_{x;y},
\]
from a matrix and a vector, to the interlacing spectra of $\mathbf Y+\mathbf g\mathbf g^{\mathsf T}$ and $\mathbf Y$, to a positive measure. The latter arrow is the finite version of the Markov--Krein correspondence, introduced by Kerov \cite{Kerov98} and used in a similar setting in \cite{DR}.

\subsection{The rank-one correspondence}

For the moment let $\mathbf Y$ be any real symmetric matrix with distinct eigenvalues $y_1>\cdots>y_N>0$. Choose orthonormal eigenvectors $v_j$. A vector $\mathbf g$ whose coordinates in this eigenbasis are all nonzero gives a rank-one perturbation $\mathbf Y+\mathbf g\mathbf g^{\mathsf T}$. Its eigenvalues will be written $x_i$.

\begin{lemma}\label{lem:rank-one-new}
The eigenvalues strictly interlace:
\[
 x_1>y_1>x_2>y_2>\cdots>x_N>y_N.
\]
For $u>0$,
\begin{equation}\label{eq:rank-one-product}
 \prod_i\frac{u+x_i}{u+y_i}
 =1+\sum_j\frac{w_j}{u+y_j},\qquad
 w_j=|\langle v_j,\mathbf g\rangle|^2.
\end{equation}
Conversely, every strict interlacing pair has this form.
\end{lemma}
\begin{proof}
The identity $\det(u+\mathbf Y+\mathbf g\mathbf g^{\mathsf T})=\det(u+\mathbf Y)\bigl(1+\mathbf g^{\mathsf T}(u+\mathbf Y)^{-1}\mathbf g\bigr)$ gives \eqref{eq:rank-one-product}. The rational function $1+\sum_jw_j/(y_j-t)$ increases strictly between its poles. Its signs at the endpoints give one zero in each interval $(y_j,y_{j-1})$, with $y_0=\infty$. Conversely the residues
\begin{equation}\label{eq:residue-weights}
 w_j=\frac{\prod_i(x_i-y_j)}{\prod_{m\ne j}(y_m-y_j)}
\end{equation}
are positive. The two rational functions in \eqref{eq:rank-one-product} have the same poles, residues, and limit at infinity, hence agree.
\end{proof}

For $N=1$, this says $x=y+w$. In the Gaussian construction it means
\[
 b(1+b)=y,\qquad a(1+a)=y+w,\qquad
 d^2=\frac w{1+2b}.
\]
Thus even $N=1$ has two free parameters, $b$ and $w$. The single-type example of \eqref{eq:single-type-new} is approached as $b\to0$. Additional variables allow several independent $y_j$, coupled through one rank-one displacement.

In the general Gaussian case, diagonalize $\mathbf B$ and set $y_j=b_j(1+b_j)$. Formula \eqref{eq:rank-one-data} gives $w_j=(1+2b_j)d_j^2$. Conversely every strict pair is realized by
\begin{equation}\label{eq:realize-pair}
 \mathbf B=\diag(b_1,\ldots,b_N),\qquad
 d_j=\sqrt{\frac{w_j}{1+2b_j}}.
\end{equation}

\subsection{Entropy in spectral coordinates}

Define the entropy function in the variable $y=b(1+b)$ by
\begin{equation}\label{eq:spectral-entropy}
 f_{\rm S}(y)=\HB\left(\frac{\sqrt{1+4y}-1}{2}\right),\qquad y\ge0.
\end{equation}
The same function appears in \cite{DR} and, with the resolvent representation of Lemma~\ref{lem:entropy-resolvent} below, in the spherical-code hierarchy of \cite[Chapter~2, proof of Proposition~8.1]{TenCh}. Define also the correlation function
\begin{equation}\label{eq:correlation-function}
 \varphi_{\rm S}(y)=\sqrt{\frac{4y}{1+4y}}.
\end{equation}
It satisfies
\begin{equation}\label{eq:energy-conversion}
 (\sqrt{1+b}-\sqrt b)^2
 =(1+2b)\bigl(1-\varphi_{\rm S}(b(1+b))\bigr).
\end{equation}

\begin{corollary}\label{cor:finite-rows}
For every strict interlacing pair, if
\[
 \sum_jw_j\bigl(1-\varphi_{\rm S}(y_j)\bigr)<\frac\Cf2,
\]
then
\[
 \liminf_n\frac1n\ln\Ddes(\lfloor\iota n\rfloor)
 \ge\sum_if_{\rm S}(x_i)-\sum_jf_{\rm S}(y_j).
\]
\end{corollary}
\begin{proof}
Use \eqref{eq:realize-pair} in Theorem~\ref{thm:gaussian-lower}. Equation \eqref{eq:energy-conversion} identifies its hypothesis $2e<\Cf$ with the displayed condition.
\end{proof}

By interlacing, $\sum_if_{\rm S}(x_i)-\sum_jf_{\rm S}(y_j)=\sum_i\int_{y_i}^{x_i}f_{\rm S}'(s)\,ds$, an integral over the disjoint intervals $(y_i,x_i)$.

\begin{lemma}\label{lem:entropy-resolvent}
For $x>0$, with $u_\xi=\tfrac14\sech^2\xi$,
\[
 f_{\rm S}'(x)=\frac12\int_0^\infty
       \frac{\sech^2\xi}{x+u_\xi}\,d\xi.
\]
\end{lemma}
\begin{proof}
For $x=a(1+a)$, so that $1+4x=(1+2a)^2$, the substitution $s=\tanh\xi$ gives
\[
 \frac12\int_0^\infty\frac{\sech^2\xi\,d\xi}{x+u_\xi}
 =2\int_0^1\frac{ds}{(1+2a)^2-s^2}
 =\frac1{1+2a}\ln\frac{1+a}a
 =\frac{d\HB(a)}{da}\,\frac{da}{dx}
 =f_{\rm S}'(x).
\]
\end{proof}

The formula shows that $f_{\rm S}'$ is positive and decreasing.

\subsection{The measure problem}

For a finite positive Borel measure $\mm$ on $(0,\infty)$ define its resolvent by
\begin{equation}\label{eq:measure-resolvent}
 g_\mm(u)=1+\int_{(0,\infty)}\frac{d\mm(y)}{u+y},\qquad u>0.
\end{equation}
\begin{definition}\label{def:measure-functionals}
The value and deficit of $\mm$ are
\begin{align}
 \Val(\mm)&=\frac12\int_0^\infty\sech^2\xi\,
                          \ln g_\mm(u_\xi)\,d\xi,\label{eq:measure-value}\\
 \Def(\mm)&=\int_{(0,\infty)}
                 \bigl(1-\varphi_{\rm S}(y)\bigr)\,d\mm(y).
 \label{eq:measure-deficit}
\end{align}
\end{definition}

Both are finite. The deficit is bounded by the total mass. For the value, $g_\mm(u_\xi)\le1+4\mm((0,\infty))\cosh^2\xi$, whose logarithm is integrable against $\sech^2\xi\,d\xi$. The value increases with the measure. It is concave because the resolvent is affine and the logarithm is concave. The deficit is linear.

Attach to a strict pair its \emph{spectral measure}
\[
 \mm_{x;y}=\sum_jw_j\delta_{y_j},
\]
with the residues from \eqref{eq:residue-weights}. It is the spectral measure of $\mathbf g$ with respect to $\mathbf Y$: its weights are the squared coordinates of $\mathbf g$ in the eigenbasis $(v_j)$ of $\mathbf Y$.

\begin{proposition}\label{prop:measure-dictionary}
The strict interlacing pairs with $N$ entries correspond bijectively to positive measures supported on exactly $N$ points. Under this correspondence,
\[
 \Val(\mm_{x;y})=\sum_if_{\rm S}(x_i)-\sum_jf_{\rm S}(y_j),
 \qquad
 \mm_{x;y}((0,\infty))=\sum_ix_i-\sum_jy_j.
\]
\end{proposition}
\begin{proof}
The bijection is Lemma~\ref{lem:rank-one-new}. By Lemma~\ref{lem:entropy-resolvent}, Tonelli's theorem and \eqref{eq:rank-one-product},
\[
 \begin{aligned}
 \sum_i\bigl(f_{\rm S}(x_i)-f_{\rm S}(y_i)\bigr)
 &=\sum_i\int_{y_i}^{x_i}f_{\rm S}'(s)\,ds
 =\frac12\int_0^\infty\sech^2\xi\,\ln\prod_i\frac{u_\xi+x_i}{u_\xi+y_i}\,d\xi\\
 &=\Val(\mm_{x;y}).
 \end{aligned}
\]
For the mass, $\prod_i\frac{u+x_i}{u+y_i}=1+\bigl(\sum_ix_i-\sum_jy_j\bigr)u^{-1}+O(u^{-2})$, while $g_{\mm}(u)=1+\mm((0,\infty))u^{-1}+O(u^{-2})$.
\end{proof}

With \eqref{eq:realize-pair}, the correspondences of this section form a chain of bijections
\[
 (\mathbf B,\mathbf d)\longmapsto(x;y)\longmapsto\mm_{x;y},
\]
from diagonal $\mathbf B$ with entries $b_1>\cdots>b_N>0$ and $\mathbf d$ with positive coordinates, to strict interlacing pairs, to positive measures supported on exactly $N$ points. Along it
\[
 \Def(\mm_{x;y})=e(\mathbf B,\mathbf d),\qquad
 \Val(\mm_{x;y})=\operatorname{Hol}(\mathbf B,\mathbf d),
\]
by $w_j=(1+2b_j)d_j^2$ with \eqref{eq:energy-conversion}, and by \eqref{eq:holevo-rows}.

For $N\ge1$ let
\begin{equation}\label{eq:RN-definition}
 R_N(\iota)=\sup\left\{\Val(\mm):
 \begin{array}{l}\mm\text{ positive, supported on }N\text{ points},\\
                 \Def(\mm)<\Cf/2\end{array}\right\}.
\end{equation}
\begin{theorem}\label{thm:measure-lower}
For every $N\ge1$ and $\iota>0$,
\[
 \liminf_n\frac1n\ln\Ddes(\lfloor\iota n\rfloor)\ge R_N(\iota).
\]
\end{theorem}
\begin{proof}
For each $\mm$ in \eqref{eq:RN-definition}, Proposition~\ref{prop:measure-dictionary} gives a strict pair to which Corollary~\ref{cor:finite-rows} applies with right side $\Val(\mm)$. Taking the supremum over $\mm$ proves the theorem.
\end{proof}

Adding an arbitrarily small atom at a new point shows that $R_N$ is nondecreasing in $N$. The strict constraint leaves room for the addition. Continuity of $\Val$ as the new weight tends to zero preserves the original value.

Compare the deficit constraint with a bound on the total mass. Let $\mm$ be atomic with $\mm((0,\infty))<\Cf/2$. Then $\Val(\mm)=\sum_i\int_{y_i}^{x_i}f_{\rm S}'$ over disjoint intervals of total length $\mm((0,\infty))$, so the decrease of $f_{\rm S}'$ gives
\[
 \Val(\mm)\le f_{\rm S}(\mm((0,\infty)))<f_{\rm S}(\Cf/2).
\]
This is the single-type exponent in \eqref{eq:single-type-new}. The deficit weights mass at $y>0$ by $1-\varphi_{\rm S}(y)<1$, so the constraint $\Def(\mm)<\Cf/2$ admits measures of larger total mass. The factor $\varphi_{\rm S}$ comes from the cross term $\tr(SPSP)$ in the expansion \eqref{eq:skew-expansion} of the skew information.

\subsection{The reciprocal measure}

Add $x_{N+1}=0$ to a strict pair. There is a probability measure $\mu$ on $\{x_1,\ldots,x_N,0\}$ such that
\begin{equation}\label{eq:reciprocal-measure}
 \frac1{g_{\mm_{x;y}}(u)}=\int\frac{u}{u+x}\,d\mu(x).
\end{equation}
To see positivity, expand $\prod_j(u+y_j)/\prod_i(u+x_i)$ in the basis $u/(u+x_i)$, including the constant term at $x=0$. Interlacing gives positive residues after division by $u$. Their sum is one, from the limit at infinity.

The two measures determine the same interlacing pair. This is the discrete Markov--Krein correspondence \cite{Kerov98,Ker00}. The spectral measure makes $g$ affine. The reciprocal measure makes $1/g$ affine. The value is
\[
 \frac12\int_0^\infty\sech^2\xi\,\ln g(u_\xi)\,d\xi
 =-\frac12\int_0^\infty\sech^2\xi\,
       \ln\left(\int\frac{u_\xi}{u_\xi+x}\,d\mu(x)\right)d\xi.
\]
Thus it is concave in $\mm_{x;y}$ and convex in its Markov--Krein transform $\mu$.
\section{The Bose lattice and its entropy}\label{sec:lattice}

Section~\ref{sec:measures} reduced the lower bound to a concave measure problem. We construct a countable measure whose finite truncations approach the answer.

\subsection{A Bose lattice}

The Bose occupation at parameter $v>0$ is
\[
 \nB(v)=\frac1{\ee^v-1}.
\]
It is the mean of the geometric probability law with ratio $\ee^{-v}$. The entropy of that law is
\begin{equation}\label{eq:bose-mode-entropy}
 \HB(\nB(v))=-\ln(1-\ee^{-v})+v\nB(v).
\end{equation}
At $b=\nB(v)$ the spectral variable $y=b(1+b)$ is
$\nB(v)(1+\nB(v))=\tfrac14\csch^2(v/2)$.

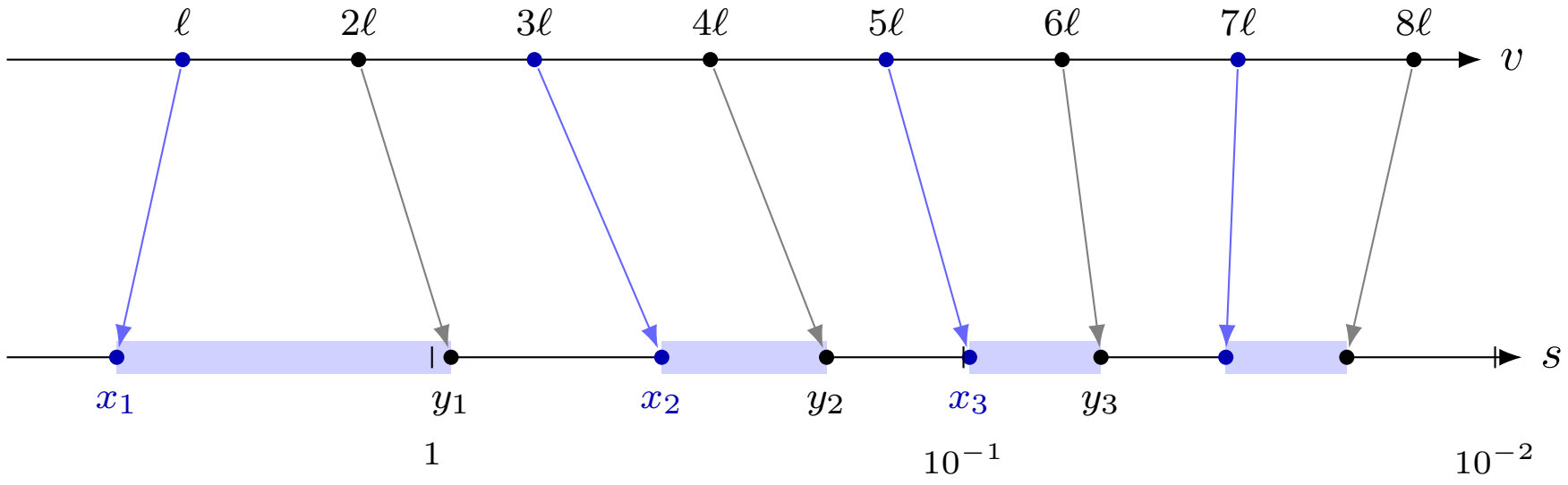
\begin{figure}[t]
\centering
\begin{tikzpicture}[>=Latex,font=\small]
 \draw[->] (0,2.2)--(10.90,2.2) node[right] {$v$};
 \draw[->] (0,0)--(11.2,0) node[right] {$s$};
 \fill[blue!18] (0.813,-.12) rectangle (3.284,.12);
 \fill[blue!18] (4.841,-.12) rectangle (6.059,.12);
 \fill[blue!18] (7.116,-.12) rectangle (8.087,.12);
 \fill[blue!18] (9.010,-.12) rectangle (9.904,.12);
 \fill[blue!70!black] (1.300,2.2) circle (1.6pt);
 \node[above,font=\scriptsize] at (1.300,2.25) {$\ell$};
 \draw[->,blue!60,thin,shorten <=2pt,shorten >=2pt] (1.300,2.2)--(0.813,0);
 \fill[blue!70!black] (0.813,0) circle (1.6pt);
 \node[below,font=\scriptsize,text=blue!70!black] at (0.813,-.12) {$x_{1}$};
 \fill[black] (2.600,2.2) circle (1.6pt);
 \node[above,font=\scriptsize] at (2.600,2.25) {$2\ell$};
 \draw[->,gray,thin,shorten <=2pt,shorten >=2pt] (2.600,2.2)--(3.284,0);
 \fill[black] (3.284,0) circle (1.6pt);
 \node[below,font=\scriptsize,text=black] at (3.284,-.12) {$y_{1}$};
 \fill[blue!70!black] (3.900,2.2) circle (1.6pt);
 \node[above,font=\scriptsize] at (3.900,2.25) {$3\ell$};
 \draw[->,blue!60,thin,shorten <=2pt,shorten >=2pt] (3.900,2.2)--(4.841,0);
 \fill[blue!70!black] (4.841,0) circle (1.6pt);
 \node[below,font=\scriptsize,text=blue!70!black] at (4.841,-.12) {$x_{2}$};
 \fill[black] (5.200,2.2) circle (1.6pt);
 \node[above,font=\scriptsize] at (5.200,2.25) {$4\ell$};
 \draw[->,gray,thin,shorten <=2pt,shorten >=2pt] (5.200,2.2)--(6.059,0);
 \fill[black] (6.059,0) circle (1.6pt);
 \node[below,font=\scriptsize,text=black] at (6.059,-.12) {$y_{2}$};
 \fill[blue!70!black] (6.500,2.2) circle (1.6pt);
 \node[above,font=\scriptsize] at (6.500,2.25) {$5\ell$};
 \draw[->,blue!60,thin,shorten <=2pt,shorten >=2pt] (6.500,2.2)--(7.116,0);
 \fill[blue!70!black] (7.116,0) circle (1.6pt);
 \node[below,font=\scriptsize,text=blue!70!black] at (7.116,-.12) {$x_{3}$};
 \fill[black] (7.800,2.2) circle (1.6pt);
 \node[above,font=\scriptsize] at (7.800,2.25) {$6\ell$};
 \draw[->,gray,thin,shorten <=2pt,shorten >=2pt] (7.800,2.2)--(8.087,0);
 \fill[black] (8.087,0) circle (1.6pt);
 \node[below,font=\scriptsize,text=black] at (8.087,-.12) {$y_{3}$};
 \fill[blue!70!black] (9.100,2.2) circle (1.6pt);
 \node[above,font=\scriptsize] at (9.100,2.25) {$7\ell$};
 \draw[->,blue!60,thin,shorten <=2pt,shorten >=2pt] (9.100,2.2)--(9.010,0);
 \fill[blue!70!black] (9.010,0) circle (1.6pt);
 \fill[black] (10.400,2.2) circle (1.6pt);
 \node[above,font=\scriptsize] at (10.400,2.25) {$8\ell$};
 \draw[->,gray,thin,shorten <=2pt,shorten >=2pt] (10.400,2.2)--(9.904,0);
 \fill[black] (9.904,0) circle (1.6pt);
 \draw (3.143,.08)--(3.143,-.08);
 \node[below,font=\tiny] at (3.143,-.5) {$1$};
 \draw (7.071,.08)--(7.071,-.08);
 \node[below,font=\tiny] at (7.071,-.5) {$10^{-1}$};
 \draw (11.000,.08)--(11.000,-.08);
 \node[below,font=\tiny] at (11.000,-.5) {$10^{-2}$};
\end{tikzpicture}
\caption{The Bose lattice for $\ell=1/2$. Top: occupation parameters $v=k\ell$, odd multiples (blue) for the $x_i$ and even multiples (black) for the $y_j$. Bottom: the spectral variable $s=\frac14\csch^2(v/2)$ on a logarithmic scale, decreasing to the right. Equal spacing in $v$ alternates the two sequences, so $x_1>y_1>x_2>y_2>\cdots$, and the shaded intervals $(y_i,x_i)$ are disjoint.}
\label{fig:bose-lattice}
\end{figure}

Fix $\ell>0$ and put
\begin{equation}\label{eq:lattice-points}
 x_i=\frac14\csch^2\bigl((i-\tfrac12)\ell\bigr),\qquad
 y_j=\frac14\csch^2(j\ell).
\end{equation}
Then $x_1>y_1>x_2>y_2>\cdots>0$. The upper rows have occupations $\nB((2i-1)\ell)$ and the lower rows have occupations $\nB(2j\ell)$. This explains both the interlacing and the parameter $\ell$: it is the spacing in occupation energy, rather than in the spectral variable $y$. Figure~\ref{fig:bose-lattice} shows the alternation.

\begin{definition}\label{def:bose-lattice-new}
The lattice measure of spacing $\ell$ is
\[
 \mm_\ell=\sum_{j\ge1}w_j\delta_{y_j},\qquad
 w_j=\frac{\cosh(j\ell)}{2\sinh^2(j\ell)}.
\]
\end{definition}

The weights decay exponentially, so $\mm_\ell$ is a finite positive measure. It lies in the larger measure class of Definition~\ref{def:measure-functionals}. Only its finite truncations will be inserted into the representation construction. The sequence $(x_i^{(N)})$ of the interlacing pair of a truncation is not exactly the truncation of $(x_i)$; we identify it through convergence of the resolvents.

The resolvent $g_{\mm_\ell}$ is simplest in the variable $u_\xi=\tfrac14\sech^2\xi$ used in $\Val$. Define
\begin{equation}\label{eq:lattice-periodic}
 F_\ell(\xi)=\sum_{j\in\ZZ}\sech(\xi-j\ell).
\end{equation}
The series is locally uniformly convergent off its poles. On the real axis it is positive, even, and $\ell$-periodic. In particular it is bounded above and bounded away from zero there.

\begin{lemma}\label{lem:lattice-resolvent}
For real $\xi$,
\[
 g_{\mm_\ell}(u_\xi)=\cosh\xi\,F_\ell(\xi).
\]
The identity continues meromorphically wherever its terms are defined.
\end{lemma}
\begin{proof}
The $j=0$ term on the right is one. Pairing $j$ with $-j$ uses
\[
 \cosh\xi\,[\sech(\xi-v)+\sech(\xi+v)]
 =\frac{\cosh v}{2\sinh^2v}
       \frac1{u_\xi+\tfrac14\csch^2v}.
\]
Summing these absolutely convergent pairs over $v=j\ell$, $j\ge1$, proves the identity.
\end{proof}

\subsection{From the resolvent to the interlacing product}

For a finite measure with finitely many atoms, \eqref{eq:rank-one-product} expresses the resolvent as a product over a finite interlacing pair. The same formula holds for $\mm_\ell$, but the accumulating poles at zero require a limit.

\begin{lemma}\label{lem:lattice-zeros}
On the negative real axis away from zero and the poles, the zeros of $g_{\mm_\ell}$ are exactly $-x_i$.
\end{lemma}
\begin{proof}
Between consecutive poles $-y_i$, the resolvent is strictly decreasing as a function of its real argument. Equivalently $t\mapsto g_{\mm_\ell}(-t)$ increases and has exactly one zero in $(y_i,y_{i-1})$. At $\xi=v+\iu\pi/2$, Lemma~\ref{lem:lattice-resolvent} gives
\[
 g_{\mm_\ell}(-\tfrac14\csch^2v)
 =\sinh v\sum_{j\in\ZZ}\csch(v-j\ell).
\]
The sum vanishes at $v=(i-\tfrac12)\ell$ by pairing terms with opposite arguments.
\end{proof}

\begin{lemma}\label{lem:lattice-product}
For $u>0$,
\[
 g_{\mm_\ell}(u)=\prod_{i\ge1}\frac{u+x_i}{u+y_i}.
\]
\end{lemma}
\begin{proof}
Let $\mm_{\ell,N}$ be the truncation of $\mm_\ell$ to its first $N$ atoms, let $(x^{(N)};y_1,\ldots,y_N)$ be the interlacing pair corresponding to it by Proposition~\ref{prop:measure-dictionary}, and fix $i\le N$; put $y_0=\infty$. On $(y_i,y_{i-1})$ the function $t\mapsto g_{\mm_{\ell,N}}(-t)=1+\sum_{j\le N}w_j/(y_j-t)$ increases strictly from $-\infty$, and its zero there is $x_i^{(N)}$. At $t=x_i$ the omitted terms $w_j/(y_j-x_i)$, $j>N$, are negative, so $g_{\mm_{\ell,N}}(-x_i)>g_{\mm_\ell}(-x_i)=0$ and
$y_i<x_i^{(N)}<x_i$. The tails converge to zero uniformly on compact subsets of $(y_i,y_{i-1})$, and the limit function increases strictly, so $x_i^{(N)}\to x_i$. The finite product is therefore bounded above by the displayed infinite product. Its limit is bounded below by every fixed partial product. Since $g_{\mm_{\ell,N}}(u)\uparrow g_{\mm_\ell}(u)$, these bounds agree.
\end{proof}

\begin{proposition}\label{prop:lattice-entropy}
The value of $\mm_\ell$ is the alternating Bose entropy
\[
 \Val(\mm_\ell)=\sum_{r\ge1}(-1)^{r-1}\HB(\nB(r\ell)).
\]
\end{proposition}
\begin{proof}
By Lemmas~\ref{lem:lattice-product} and \ref{lem:entropy-resolvent} and Tonelli's theorem,
\[
 \Val(\mm_\ell)=\frac12\int_0^\infty\sech^2\xi\,\ln\prod_{i\ge1}\frac{u_\xi+x_i}{u_\xi+y_i}\,d\xi=\sum_{i\ge1}\bigl(f_{\rm S}(x_i)-f_{\rm S}(y_i)\bigr).
\] By \eqref{eq:lattice-points} and $\nB(v)(1+\nB(v))=\tfrac14\csch^2(v/2)$, $x_i=\nB(v)(1+\nB(v))$ with $v=(2i-1)\ell$ and $y_i=\nB(v)(1+\nB(v))$ with $v=2i\ell$. Hence $f_{\rm S}(x_i)=\HB(\nB((2i-1)\ell))$ and $f_{\rm S}(y_i)=\HB(\nB(2i\ell))$, and interleaving the two sums gives the stated alternating sum. It is absolutely convergent since $\HB(\nB(v))=O(v\ee^{-v})$ at infinity.
\end{proof}

\subsection{The triangular-number law}

Recall $Z(\ell)$ from \eqref{eq:partition}. Gauss's product identity is
\begin{equation}\label{eq:gauss-product}
 Z(\ell)=\prod_{r\ge1}\frac{1-q^{2r}}{1-q^{2r-1}},\qquad q=\ee^{-\ell}.
\end{equation}
It follows from Jacobi's triple product \cite[Section~20.5]{DLMF}. Pairing the two equal terms in the bilateral triangular-number sum gives the unilateral sum defining $Z$. The products and their derivatives converge locally uniformly for $\ell>0$.

Define a probability law on the nonnegative integers by
\begin{equation}\label{eq:gibbs-law}
 p_\ell(r)=Z(\ell)^{-1}\ee^{-\ell T_r},\qquad
 T_r=\frac{r(r+1)}2.
\end{equation}
It is the Gibbs law at inverse temperature $\ell$ for the Hamiltonian $r\mapsto T_r$. Its mean energy is
\begin{equation}\label{eq:mean-energy}
 \Eng(\ell)=\sum_rT_rp_\ell(r)=-\frac{d}{d\ell}\ln Z(\ell).
\end{equation}

\begin{lemma}\label{lem:lattice-deficit}
The deficit of $\mm_\ell$ is
\[
 \Def(\mm_\ell)=\frac14\sum_{j\ge1}\sech^2(j\ell/2)=\Eng(\ell).
\]
\end{lemma}
\begin{proof}
At $y_j=\tfrac14\csch^2(j\ell)$ one has $\varphi_{\rm S}(y_j)=\sech(j\ell)$. With $q=\ee^{-\ell}$,
\[
 \begin{aligned}
 w_j\bigl(1-\varphi_{\rm S}(y_j)\bigr)
 &=\frac{\cosh(j\ell)-1}{2\sinh^2(j\ell)}
 =\frac1{2(1+\cosh(j\ell))}\\
 &=\frac{q^j}{(1+q^j)^2}
 =\sum_{r\ge1}(-1)^{r-1}rq^{rj}.
 \end{aligned}
\]
The double sum converges absolutely, so summing over $j$ gives
\[
 \Def(\mm_\ell)=\sum_{r\ge1}(-1)^{r-1}\frac{rq^r}{1-q^r}.
\]
Since $\frac{d}{d\ell}\ln(1-q^m)=\frac{mq^m}{1-q^m}$, the logarithm of \eqref{eq:gauss-product} gives
\[
 -\frac{d}{d\ell}\ln Z(\ell)
 =\sum_{r\ge1}\Bigl(\frac{(2r-1)q^{2r-1}}{1-q^{2r-1}}-\frac{2rq^{2r}}{1-q^{2r}}\Bigr)
 =\Def(\mm_\ell).
\]
\end{proof}

\begin{lemma}\label{lem:lattice-gibbs}
The value of $\mm_\ell$ is the Gibbs entropy:
\[
 \Val(\mm_\ell)=\ln Z(\ell)+\ell\Eng(\ell)
 =-\sum_rp_\ell(r)\ln p_\ell(r).
\]
\end{lemma}
\begin{proof}
By \eqref{eq:bose-mode-entropy}, $\HB(\nB(v))=(1-v\partial_v)[-\ln(1-\ee^{-v})]$, and for $v=r\ell$ the operator $v\partial_v$ is $\ell\partial_\ell$. The logarithm of \eqref{eq:gauss-product} is $\ln Z(\ell)=\sum_{r\ge1}(-1)^{r-1}[-\ln(1-q^r)]$, and the series may be differentiated termwise. Hence, by Proposition~\ref{prop:lattice-entropy},
\[
 \begin{aligned}
 \Val(\mm_\ell)
 &=\sum_{r\ge1}(-1)^{r-1}(1-\ell\partial_\ell)[-\ln(1-q^r)]\\
 &=(1-\ell\partial_\ell)\ln Z(\ell)
 =\ln Z(\ell)+\ell\Eng(\ell).
 \end{aligned}
\]
By \eqref{eq:gibbs-law}, $-\ln p_\ell(r)=\ln Z(\ell)+\ell T_r$, so $-\sum_rp_\ell(r)\ln p_\ell(r)=\ln Z(\ell)+\ell\Eng(\ell)$.
\end{proof}

Thus the value of $\mm_\ell$, an alternating sum of entropies of geometric laws, is the entropy of the single law $p_\ell$ on the triangular numbers. In the second form, the minimization over $\ell$ in \eqref{eq:rate} is a Legendre transform of $\ln Z$.

\begin{lemma}\label{lem:energy-bijection}
The function $\Eng$ decreases continuously and strictly from $\infty$ to $0$ as $\ell$ increases from $0$ to $\infty$.
\end{lemma}
\begin{proof}
Differentiating \eqref{eq:mean-energy} gives $\Eng'=-\operatorname{Var}_{p_\ell}(T)<0$. The series in Lemma~\ref{lem:lattice-deficit} tends to zero at infinity. Comparing that decreasing series with its integral gives
$\Eng(\ell)\ge[1-\tanh(\ell/2)]/(2\ell)$, which diverges at zero.
\end{proof}

By Lemma~\ref{lem:energy-bijection}, for each $\iota>0$ there is a unique $\ell(\iota)$ with
\begin{equation}\label{eq:energy-match}
 \Eng(\ell(\iota))=\frac{\iota(1+\iota)}2.
\end{equation}
The derivative of the bracket in \eqref{eq:rate} is $\Cf/2-\Eng(\ell)$. It is negative before this value of $\ell$ and positive after it. Hence the minimum in \eqref{eq:rate} is attained exactly at \eqref{eq:energy-match}.

\begin{proposition}\label{prop:gibbs-maximum}
Among probability laws on $\{0,1,2,\ldots\}$ with mean triangular energy at most $\Eng(\ell)$, the law $p_\ell$ maximizes entropy. Its maximum is $\ln Z(\ell)+\ell\Eng(\ell)$.
\end{proposition}
\begin{proof}
For any such law $p$, nonnegativity of the relative entropy of $p$ with respect to $p_\ell$ gives
$-\sum p\ln p\le\ln Z(\ell)+\ell\sum p(r)T_r$.
Equality holds for $p=p_\ell$.
\end{proof}

\subsection{Optimality of $\mm_\ell$ for the measure problem}

We show that $\mm_\ell$ maximizes $\Val-\ell\Def$ over all finite positive measures (Proposition~\ref{prop:measure-support}). This is not needed for the lower bound in Theorem~A. It shows that $\mm_\ell$ is the right choice already at the level of the measure problem, without the upper bound of Sections~\ref{sec:transform}--\ref{sec:solution}.

For real $v$ define
\[
 Y_\ell(v)=\int_0^\ell\frac{F_\ell(\xi-v)}{F_\ell(\xi)}\,d\xi.
\]
Cutting the real line into periods gives the equivalent formula
\begin{equation}\label{eq:ratio-unfold}
 Y_\ell(v)=\int_\RR\frac{\sech(\xi-v)}{F_\ell(\xi)}\,d\xi.
\end{equation}
Since $F_\ell$ has a positive lower bound, the integral in \eqref{eq:ratio-unfold} converges. The function $Y_\ell$ is even and $\ell$-periodic.

\begin{lemma}\label{lem:periodic-jensen}
For every real $v$, $Y_\ell(v)\ge\ell$. Moreover $Y_\ell(j\ell)=\ell$ for every integer $j$.
\end{lemma}
\begin{proof}
The periodic function
$h(\xi)=\ln F_\ell(\xi-v)-\ln F_\ell(\xi)$ has integral zero over a period. Jensen's inequality gives
$\ell^{-1}\int_0^\ell\ee^{h(\xi)}d\xi\ge1$.
For $v\in\ell\ZZ$, $h=0$ and equality holds.
\end{proof}

The first variation of $\Val$ at $\mm_\ell$ in the direction of an atom at $y$ is
\begin{equation}\label{eq:first-variation}
 k_\ell(y)=\frac12\int_0^\infty
 \frac{\sech^2\xi}{g_{\mm_\ell}(u_\xi)(u_\xi+y)}\,d\xi.
\end{equation}
It is positive.

\begin{lemma}\label{lem:variation-certificate}
If $y=\tfrac14\csch^2v$ with $v>0$, then
\[
 k_\ell(y)=\ell-\sech v\,Y_\ell(v)
 \le\ell\bigl(1-\varphi_{\rm S}(y)\bigr).
\]
Equality holds at every lattice point $y_j$.
\end{lemma}
\begin{proof}
Substitute Lemma~\ref{lem:lattice-resolvent} into \eqref{eq:first-variation}. Pairing the two hyperbolic fractions gives
\[
 \frac{\sech^2\xi}{g_{\mm_\ell}(u_\xi)(u_\xi+y)}
 =\frac4{F_\ell(\xi)}
 \left[\sech\xi-
 \frac{\sech(\xi-v)+\sech(\xi+v)}{2\cosh v}\right].
\]
Evenness and \eqref{eq:ratio-unfold} give the identity. Lemma~\ref{lem:periodic-jensen} and $\varphi_{\rm S}(y)=\sech v$ give the inequality, with equality at $v=j\ell$.
\end{proof}

\begin{proposition}\label{prop:measure-support}
For every finite positive measure $\mm$ and every $\ell>0$,
\[
 \Val(\mm)-\ell\Def(\mm)\le\ln Z(\ell).
\]
Equality holds when $\mm=\mm_\ell$.
\end{proposition}
\begin{proof}
For $u>0$, the tangent inequality $\ln s-\ln t\le(s-t)/t$ and \eqref{eq:measure-resolvent} give
\[
 \ln g_\mm(u)-\ln g_{\mm_\ell}(u)
 \le\int\frac{d\mm(y)}{g_{\mm_\ell}(u)(u+y)}-\int\frac{d\mm_\ell(y)}{g_{\mm_\ell}(u)(u+y)}.
\]
Put $u=u_\xi$, multiply by $\frac12\sech^2\xi$ and integrate over $\xi>0$. Both integrands on the right are nonnegative, so by Tonelli's theorem each term may be integrated in $\xi$ first, which gives $k_\ell$ by \eqref{eq:first-variation}. By \eqref{eq:measure-value},
\[
 \Val(\mm)-\Val(\mm_\ell)\le\int k_\ell\,d\mm-\int k_\ell\,d\mm_\ell.
\]
Every $y>0$ has the form $\tfrac14\csch^2v$ with $v>0$, so Lemma~\ref{lem:variation-certificate} gives $k_\ell\le\ell(1-\varphi_{\rm S})$ on $(0,\infty)$, with equality at the atoms $y_j$ of $\mm_\ell$. Hence, by \eqref{eq:measure-deficit},
\[
 \int k_\ell\,d\mm\le\ell\Def(\mm),\qquad\int k_\ell\,d\mm_\ell=\ell\Def(\mm_\ell),
\]
and therefore $\Val(\mm)-\ell\Def(\mm)\le\Val(\mm_\ell)-\ell\Def(\mm_\ell)$. By Lemmas~\ref{lem:lattice-deficit} and \ref{lem:lattice-gibbs}, the right side is $\ln Z(\ell)+\ell\Eng(\ell)-\ell\Eng(\ell)=\ln Z(\ell)$.
\end{proof}

It follows that the supremum of $\Val(\mm)$ over finite positive measures with $\Def(\mm)\le\Cf/2$ is $\Rdes(\iota)$, attained by $\mm_{\ell(\iota)}$. The same value is the supremum over finite atomic measures with strict deficit inequality: the truncations of $\mm_{\ell(\iota)}$ satisfy the strict inequality and their values increase to $\Val(\mm_{\ell(\iota)})$.

\begin{theorem}[the asymptotic lower bound]\label{thm:lower-new}
For every $\iota>0$,
\[
 \liminf_n\frac1n\ln\Ddes(\lfloor\iota n\rfloor)\ge\Rdes(\iota),
 \qquad R_N(\iota)\uparrow\Rdes(\iota).
\]
\end{theorem}
\begin{proof}
Take $\ell=\ell(\iota)$. The truncation $\mm_{\ell,N}$ of the proof of Lemma~\ref{lem:lattice-product} has deficit strictly below $\Cf/2$ and value increasing to $\ln Z(\ell)+\ell\Cf/2$. Theorem~\ref{thm:measure-lower} then gives the lower bound, since $\ln Z(\ell)+\ell\Cf/2=\Rdes(\iota)$ at $\ell=\ell(\iota)$. Proposition~\ref{prop:measure-support} bounds every $R_N$ by the same value.
\end{proof}
\section{Generating functions and subharmonic bounds}\label{sec:transform}

Section~\ref{sec:lattice} proved the lower bound in Theorem~A. We now bound the value of every auxiliary from above.

\subsection{The generating function}

Let $f$ be an auxiliary of strength $k$. Its absolutely summable coefficients define a holomorphic function on the unit disk $\D$:
\begin{equation}\label{eq:coefficient-transform}
 F_f(z)=\sum_{j\ge0}f_jz^j.
\end{equation}
$F_f$ is continuous on the closed disk. It satisfies $F_f(0)=f_0>0$ and $F_f(1)=f(1)$.

\begin{definition}\label{def:log-transform}
The Fourier mass, Fourier rate, and normalized log modulus are
\[
 M(f)=\sum_j|f_j|,\qquad
 R(f)=\frac1n\ln\frac{M(f)}{f_0},\qquad
 u_f(z)=\frac1n\ln\frac{|F_f(z)|}{M(f)}.
\]
At a zero of $F_f$ the log modulus has value $-\infty$.
\end{definition}

The function $u_f$ is subharmonic. The normalization gives $u_f\le0$ and $u_f(0)=-R(f)$.

Since $M(f)\ge f(1)$, a bound on $R(f)$ bounds the logarithm of the objective. We may restrict to auxiliaries with $f(1)>0$: an auxiliary with $f(1)=0$ has value zero.

\begin{lemma}\label{lem:half-mass-new}
If $f(1)>0$, then for every $0<r<1$,
\[
 \max_{|z|=r}u_f(z)>
 \frac kn\ln r-\frac1n\ln\bigl(2(k+1)\bigr).
\]
\end{lemma}
\begin{proof}
All positive coefficients have degree at most $k$. Their sum is
$\sum_{j\le k}f_j^+=(M(f)+f(1))/2>M(f)/2$.
At least one, say $f_j$ with $j\le k$, therefore exceeds $M(f)/(2(k+1))$. By Cauchy's integral formula $f_jr^j=\frac1{2\pi}\int_0^{2\pi}F_f(r\ee^{\iu\theta})\ee^{-\iu j\theta}\,d\theta$, so $\max_{|z|=r}|F_f|\ge f_jr^j>M(f)r^k/(2(k+1))$.
\end{proof}

For $t\in[-1,1]$ set
\begin{equation}\label{eq:poisson-transform}
 \beta_t(z)=\sum_{j\ge0}h_jP_j(t)z^j.
\end{equation}
For a finite positive measure $\mu$ on $[-1,1]$, the generating function $\sum_jh_j\bigl(\int P_j\,d\mu\bigr)z^j$ of its harmonic coefficients is linear in $\mu$. It is $\beta_t$ for the point mass $\delta_t$, and $F_f$ for $f\,d\nu_n$. Hence
\begin{equation}\label{eq:F-average}
 F_f(z)=\int f(t)\beta_t(z)\,d\nu_n(t).
\end{equation}

\begin{lemma}\label{lem:poisson-new}
For $|z|<1$,
\[
 \beta_t(z)=(1-z^2)(1-2tz+z^2)^{-n/2}.
\]
\end{lemma}
\begin{proof}
Apply $\alpha_n^{-1}(z\partial_z+\alpha_n)$ to the Gegenbauer generating function
$(1-2tz+z^2)^{-\alpha_n}=\sum_jC_j^{\alpha_n}(t)z^j$.
The coefficient identity is $h_jP_j=(j+\alpha_n)C_j^{\alpha_n}/\alpha_n$.
\end{proof}

The roots of $1-2tz+z^2$ lie on the unit circle. Thus $\beta_t$ is holomorphic and zero-free in $\D$, with the branch of $(1-2tz+z^2)^{-n/2}$ equal to $1$ at $z=0$. Define
\begin{equation}\label{eq:finite-envelope-new}
 \Xi_n(z)=\frac1n\ln\max_{-1\le t\le1}|\beta_t(z)|.
\end{equation}
It is continuous. It is also subharmonic, being a locally bounded upper envelope of harmonic log moduli, with continuous dependence on the parameter $t$ \cite[Theorem~2.4.7]{Ransford}.
Since $\int\beta_t(z)\,d\nu_n(t)=1$, $\Xi_n\ge0$.

\begin{lemma}\label{lem:envelope-new}
Every auxiliary satisfies
\[
 u_f(z)\le\min\{0,\Xi_n(z)-R(f)\}.
\]
\end{lemma}
\begin{proof}
Since $f\,d\nu_n$ is a positive measure of mass $f_0$, \eqref{eq:F-average} gives $|F_f(z)|\le f_0\exp(n\Xi_n(z))$. The other bound is the triangle inequality $|F_f(z)|\le M(f)$.
\end{proof}

\subsection{The largest subharmonic minorant}

Let $\psi$ be a continuous function on $\D$, bounded above, with a subharmonic minorant. The upper semicontinuous regularization of the supremum of all subharmonic minorants of $\psi$ is subharmonic \cite[Theorem~3.4.2]{Ransford}; it is the \emph{largest subharmonic minorant} of $\psi$. The obstacles below are bounded below, so constants are subharmonic minorants.

For a real level $R$ define the finite-dimensional obstacle and the \emph{finite obstacle solution} by
\[
 \begin{gathered}
 \psi_{n,R}(z)=\min\{0,\Xi_n(z)-R\},\\
 V_{n,R}=\sup{}^*\{v\text{ subharmonic}:v\le\psi_{n,R}\}.
 \end{gathered}
\]
The star denotes the upper semicontinuous regularization. The obstacles decrease when $R$ increases, so the finite obstacle solutions also decrease.

\begin{theorem}\label{thm:finite-barrier-new}
If some $r\in(0,1)$ satisfies
\[
 \max_{|z|=r}V_{n,R}(z)+\frac1n\ln\bigl(2(k+1)\bigr)
 \le\frac kn\ln r,
\]
then $n^{-1}\ln\Ddes(k)\le R$.
\end{theorem}
\begin{proof}
If an auxiliary had $R(f)\ge R$, Lemma~\ref{lem:envelope-new} would make $u_f$ a subharmonic minorant of $\psi_{n,R}$. Hence $u_f\le V_{n,R}$, contradicting Lemma~\ref{lem:half-mass-new}. Thus $f(1)/f_0\le\exp(nR(f))<\exp(nR)$ for every auxiliary of positive value.
\end{proof}

\subsection{The limit envelope}

Define
\begin{equation}\label{eq:Theta-new}
 \Theta(z)=-\frac12\ln\min_{-1\le t\le1}|1-2tz+z^2|.
\end{equation}
Then
\begin{equation}\label{eq:envelope-exact-new}
 \Xi_n(z)=\Theta(z)+\frac1n\ln|1-z^2|.
\end{equation}
The last term is harmonic on the disk and tends locally uniformly to zero, and $\Theta=\Xi_n-\frac1n\ln|1-z^2|$ is continuous and subharmonic. It satisfies $\Theta(0)=0$.

\begin{definition}\label{def:barrier-new}
For $R\in\RR$ set
\[
 \psi_R=\min\{0,\Theta-R\},\qquad
 V_R=\sup{}^*\{v\text{ subharmonic on }\D:v\le\psi_R\}.
\]
We call $V_R$ the \emph{obstacle solution}. Define its \emph{slope} and the \emph{barrier exponent} by
\[
 \slope(R)=\sup_{0<r<1}
       \frac{\max_{|z|=r}V_R(z)}{\ln r},
 \qquad
 \Rbar(\iota)=\sup\{R:\slope(R)\le\iota\}.
\]
\end{definition}

The denominator in the slope is negative. Since $V_R\le0$, the slope is nonnegative. Increasing $R$ lowers $V_R$ and increases $\slope(R)$.

\begin{lemma}\label{lem:finite-comparison-new}
On the disk,
\[
 V_{n,R}\le V_{R-\ln2/n}.
\]
\end{lemma}
\begin{proof}
Equation \eqref{eq:envelope-exact-new} and $|1-z^2|\le2$ give
$\psi_{n,R}\le\psi_{R-\ln2/n}$, so every subharmonic minorant of $\psi_{n,R}$ is one of $\psi_{R-\ln2/n}$.
\end{proof}

\begin{theorem}[the asymptotic barrier]\label{thm:barrier-new}
For every $\iota>0$,
\[
 \limsup_n\frac1n\ln\Ddes(\lfloor\iota n\rfloor)\le\Rbar(\iota).
\]
\end{theorem}
\begin{proof}
Choose $\Rbar(\iota)<R'<R$. Since $\slope(R')>\iota$, some circle satisfies
$\max V_{R'}\le(\iota+\delta)\ln r$ with $\delta>0$.
For large $n$, Lemma~\ref{lem:finite-comparison-new} bounds $V_{n,R}$ by $V_{R'}$. The fixed margin $\delta|\ln r|$ absorbs $n^{-1}\ln(2(k+1))$. Theorem~\ref{thm:finite-barrier-new} applies. Letting $R$ decrease to $\Rbar(\iota)$ completes the proof.
\end{proof}

Dropping the subharmonicity requirement, that is, replacing $V_R$ by $\psi_R$, gives the coefficient bound $\HB(\iota)$ of Proposition~\ref{prop:dimension-bounds}; compare \cite[Remark~3.10]{DR}. On the positive real radius
\[
 \Theta(r)=-\ln(1-r),\qquad \Theta(z)\le\Theta(|z|).
\]
The inequality follows by writing $t=\cos\theta$ and bounding
$|z-\ee^{\iu\theta}||z-\ee^{-\iu\theta}|\ge(1-|z|)^2$.
If $\slope(R)\le\iota$, then $\iota\ln r\le\max_{|z|=r}V_R\le\max_{|z|=r}\psi_R$ forces
\[
 R\le-\ln(1-r)-\iota\ln r\quad(0<r<1).
\]
Minimizing at $r=\iota/(1+\iota)$ gives $\Rbar(\iota)\le\HB(\iota)$.
\section{The Joukowski map and the gradient coordinate}\label{sec:geometry}

Section~\ref{sec:transform} reduced the upper bound to the obstacle solution in the disk. The Joukowski map turns its obstacle into a function of the distance to the slit $[-1,1]$. In the coordinate given by the complex gradient of the solution, the boundary of the contact set becomes a segment of the imaginary axis.

\subsection{The disk as a slit plane}

The polynomial $1-2tz+z^2$ of Lemma~\ref{lem:poisson-new} has the factorization
\begin{equation}\label{eq:joukowski-factor}
 1-2tz+z^2=2z\bigl(w(z)-t\bigr),\qquad
 w(z)=\frac12(z+z^{-1}).
\end{equation}
In particular
\[
|1-2tz+z^2|=2|z|\,|w(z)-t|,
\]
so minimizing over $t\in[-1,1]$ gives $2|z|\dist(w(z),[-1,1])$.

Let $\CC_{\rm sl}=\CC\setminus[-1,1]$ be the slit plane and $\D^\times=\D\setminus\{0\}$ the punctured disk.

\begin{lemma}\label{lem:joukowski}
The Joukowski map
\[
 w:\D^\times\to\CC_{\rm sl},\qquad z\mapsto\tfrac12(z+z^{-1}),
\]
is a conformal bijection. Its inverse is
\[
 \CC_{\rm sl}\to\D^\times,\qquad w\mapsto w-\sqrt{w^2-1},
\]
with the branch of $\sqrt{w^2-1}$ on $\CC_{\rm sl}$ asymptotic to $w$ at infinity. As $z\to0$, $w(z)\to\infty$. The map extends continuously to the unit circle by $\ee^{\iu\theta}\mapsto\cos\theta$, sending the upper and lower semicircles to the lower and upper sides of the slit.
\end{lemma}
\begin{proof}
For $w\in\CC$ the equation $\frac12(z+z^{-1})=w$ is $z^2-2wz+1=0$, whose two roots have product one. If $w\in[-1,1]$ the roots are $\ee^{\pm\iu\theta}$ with $\cos\theta=w$, both on the unit circle. Otherwise neither root lies on the circle, since $\frac12(\ee^{\iu\theta}+\ee^{-\iu\theta})=\cos\theta\in[-1,1]$, so exactly one root lies in $\D^\times$. Thus $w$ maps $\D^\times$ bijectively onto $\CC_{\rm sl}$. It is holomorphic with $w'(z)=\frac12(1-z^{-2})\ne0$ on $\D^\times$, hence conformal. The root in $\D^\times$ is the one of smaller modulus, $w-\sqrt{w^2-1}$ for the stated branch. Finally $\Im w(r\ee^{\iu\theta})=\frac12(r-r^{-1})\sin\theta$, which is negative for $0<r<1$ and $0<\theta<\pi$.
\end{proof}

\begin{definition}\label{def:green-new}
The Green function of the slit plane with pole at infinity is
\[
 g_\infty(w)=\ln|w+\sqrt{w^2-1}|.
\]
\end{definition}

It is harmonic off the slit, zero at the slit, and asymptotic to $\ln|2w|$ at infinity. The inverse formula gives
\begin{equation}\label{eq:green-correspondence}
 g_\infty(w(z))=\ln(1/|z|).
\end{equation}
Combining this with \eqref{eq:joukowski-factor} expresses the limit envelope as
\begin{equation}\label{eq:distance-envelope}
 \Theta(z)=\frac12g_\infty(w)-\frac12\ln2
                        -\frac12\ln\dist(w,[-1,1]).
\end{equation}

\begin{definition}\label{def:slit-obstacle}
For a level $R$, put
\[
 \phi_R(w)=-R-\frac12\ln2-\frac12\ln\dist(w,[-1,1]),
\]
\[
 \psi_R^{\rm sl}(w)=\min\{-g_\infty(w)/2,\phi_R(w)\}.
\]
Let $W_R$ be the largest subharmonic minorant of $\psi_R^{\rm sl}$, with the same upper regularization convention as before.
\end{definition}

A subharmonic function lying below an obstacle is \emph{admissible} for that obstacle.

\begin{lemma}\label{lem:disk-slit}
The functions $V_R$ and $W_R$ correspond by
\begin{equation}\label{eq:disk-slit}
 V_R(z)=W_R(w(z))+\frac12\ln(1/|z|).
\end{equation}
Moreover $W_R$ tends to zero at the slit.
\end{lemma}
\begin{proof}
Write $h(z)=\frac12\ln(1/|z|)$. By \eqref{eq:green-correspondence} and \eqref{eq:distance-envelope}, $\psi_R=\psi_R^{\rm sl}\circ w+h$ on $\D^\times$. Since $w$ is conformal and $h$ is harmonic on $\D^\times$, $v\mapsto v\circ w+h$ is an order-preserving bijection from the functions admissible for $\psi_R^{\rm sl}$ onto those admissible for $\psi_R$ on $\D^\times$, and it preserves suprema and upper regularizations. Functions admissible for $\psi_R$ on $\D^\times$ are bounded above by $0$, so each extends to a subharmonic function on $\D$, whose value at $0$ is its upper limit there, at most $\psi_R(0)$. This gives \eqref{eq:disk-slit}.

Taking $t=\Re z$ in \eqref{eq:Theta-new} gives $1-2tz+z^2=1-|z|^2$. Since $\ln x\le x$, the subharmonic function $\frac12\ee^{2R}(|z|^2-1)$ is admissible for $\psi_R$, so $\frac12\ee^{2R}(|z|^2-1)\le V_R\le0$. As $w$ tends to the slit, $|z|\to1$, and \eqref{eq:disk-slit} gives $W_R(w)\to0$.
\end{proof}

In the strip $|\Re w|<1$, the nearest point of the slit lies directly below or above $w$. Hence
\begin{equation}\label{eq:height-obstacle}
 \phi_R(X+\iu Y)=-R-\frac12\ln(2|Y|)
 \qquad(|X|<1).
\end{equation}
$\phi_R$ depends only on $Y$ there. Its Laplacian is $1/(2Y^2)>0$.

\subsection{Ellipses and the complex gradient}

The slope in Definition~\ref{def:barrier-new} is a supremum over circles $|z|=r$. Their images under the Joukowski map are ellipses with foci $\pm1$. For $s>0$ put
\[
 E_s=\{\cosh(s+\iu\theta):0\le\theta<2\pi\}.
\]
The semi-axes are $\cosh s$ and $\sinh s$. Substituting $z=\ee^{-s-\iu\theta}$ gives $w(z)=\cosh(s+\iu\theta)$ and $g_\infty=s$ on $E_s$.

\begin{lemma}\label{lem:ellipse-slope}
In the slit coordinate,
\[
 \slope(R)=\sup_{s>0}\left[-\frac{\max_{E_s}W_R}{s}-\frac12\right].
\]
\end{lemma}
\begin{proof}
Use Lemma~\ref{lem:disk-slit} on $|z|=\ee^{-s}$ and divide by $\ln|z|=-s$.
\end{proof}

If $W$ is harmonic on a domain $\Omega$, define its negative complex gradient as the holomorphic map
\begin{equation}\label{eq:complex-gradient-new}
 \gradvar:\Omega\to\CC,\qquad
 w\mapsto-2\partial_wW=-\partial_XW+\iu\partial_YW.
\end{equation}
The factor two uses the convention $\partial_w=(\partial_X-\iu\partial_Y)/2$. When $W$ decreases in both coordinates, $\gradvar$ lies in the lower right quadrant
\[
 \Qd=\{\gradvar:\Re\gradvar>0,\ \Im\gradvar<0\}.
\]
Section~\ref{sec:elliptic} constructs a conformal inverse $w=\hod(\gradvar)$ on $\Qd$.

\begin{lemma}\label{lem:complex-legendre-new}
Suppose the complex gradient \eqref{eq:complex-gradient-new} is a conformal bijection of $\Omega$ onto a domain $\Omega^*$, with inverse $\hod:\Omega^*\to\Omega$. Then the Legendre transform
\[
 W^*:\Omega^*\to\RR,\qquad
 \gradvar\mapsto W(\hod(\gradvar))+\Re(\gradvar\,\hod(\gradvar)),
\]
is harmonic and satisfies $2\partial_{\gradvar}W^*=\hod$.
\end{lemma}
\begin{proof}
Write $w=\hod(\gradvar)$. Since $dW=-\Re(\gradvar\,dw)$, differentiation gives
$dW^*=\Re(w\,d\gradvar)$. Thus $2\partial_{\gradvar}W^*=\hod$ is holomorphic, and $W^*$ is harmonic.
\end{proof}

Suppose that $W_R$ is harmonic and decreasing in both coordinates on a region $\Omega_+$ of the first quadrant, bounded by a curve in the strip on which $W_R=\phi_R$, a segment of the imaginary axis below that curve, the slit $[0,1]$ and the ray $[1,\infty)$. Where $W_R=\phi_R$ in the strip, equality of gradients gives
\begin{equation}\label{eq:free-gradient}
 \gradvar=-\frac{\iu}{2Y}.
\end{equation}
Since $W_R=0$ on the slit, $\gradvar$ is imaginary there. The symmetries $W_R(\bar w)=W_R(w)=W_R(-\bar w)$ make $\gradvar$ imaginary on the imaginary segment and real on the ray. So $\gradvar$ maps the curve, the segment and the slit into the negative imaginary axis. If their images are $-\iu(0,A)$, $-\iu(A,B)$ and $-\iu(B,\infty)$, with $0<A<B$, then by \eqref{eq:free-gradient} the curve lies in $Y>1/(2A)$ and the segment is $\iu(0,1/(2A))$. The correspondence is
\begin{center}\small
\begin{tabular}{@{}p{.40\textwidth}p{.23\textwidth}p{.29\textwidth}@{}}
\toprule
Boundary in the slit plane & Gradient values & Data for $W^*$\\\midrule
contact curve, $Y>1/(2A)$ & $-\iu(0,A)$ & $-R+\tfrac12+\tfrac12\ln v$\\
segment $\iu(0,1/(2A))$ & $-\iu(A,B)$ & zero normal derivative\\
slit from $0$ to $1$ & $-\iu(B,\infty)$ & zero value\\
real ray from $1$ to $\infty$ & $(0,\infty)$ & zero normal derivative\\
\bottomrule
\end{tabular}
\end{center}
Here $\gradvar=-\iu v$ on the negative imaginary axis. On the contact curve the value of $W^*$ follows from $\Re(\gradvar w)=vY=1/2$.

Subtract $\tfrac12\ln|\gradvar|+\tfrac12-R$ from $W^*$. The result vanishes on $-\iu(0,A)$ and equals $R-\tfrac12-\tfrac12\ln v$ on $-\iu(B,\infty)$. The two remaining intervals retain zero normal derivative, because $\ln|\gradvar|$ has zero normal derivative on either coordinate axis away from zero. The resulting data on the four intervals are exactly the mixed boundary data of the spherical code potential in \cite[Section~4]{DR}.

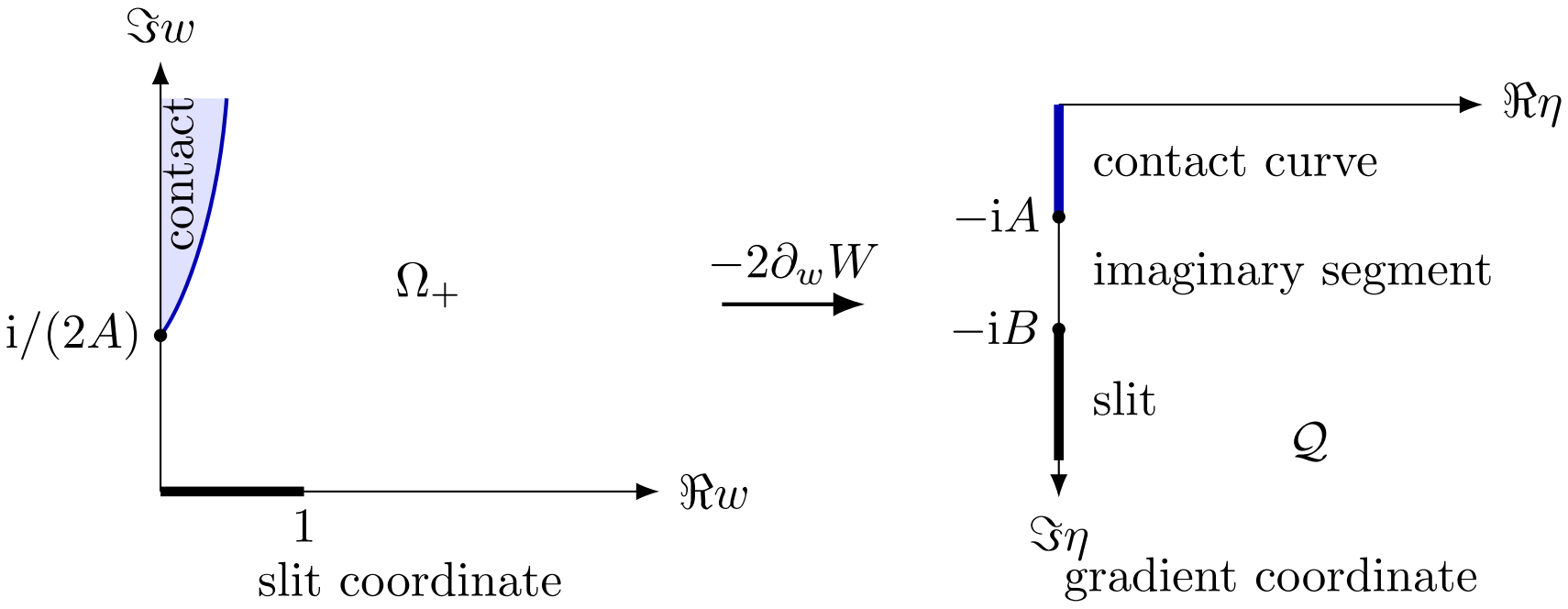
\begin{figure}[t]
\centering
\begin{tikzpicture}[scale=.90,>=Latex,font=\small]
 \begin{scope}
 \fill[blue!12] (0,1.25) .. controls (.18,1.48) and (.46,2.2) .. (.53,3.15) -- (0,3.15) -- cycle;
 \draw[->] (0,0)--(4,0) node[right] {$\Re w$};
 \draw[->] (0,0)--(0,3.45) node[above] {$\Im w$};
 \draw[line width=2pt] (0,0)--(1.15,0);
 \node[below] at (1.15,0) {$1$};
 \draw[blue!70!black,thick] (0,1.25) .. controls (.18,1.48) and (.46,2.2) .. (.53,3.15);
 \fill (0,1.25) circle (1.5pt);
 \node[left] at (0,1.25) {$\iu/(2A)$};
 \node at (2.15,1.65) {$\Omega_+$};
 \node[rotate=90] at (.14,2.55) {contact};
 \node at (2,-.7) {slit coordinate};
 \end{scope}
 \draw[->,thick] (4.5,1.5)--(5.65,1.5) node[midway,above] {$-2\partial_wW$};
 \begin{scope}[shift={(7.2,3.1)}]
 \draw[->] (0,0)--(3.4,0) node[right] {$\Re\gradvar$};
 \draw[->] (0,0)--(0,-3.15) node[below] {$\Im\gradvar$};
 \draw[blue!70!black,line width=2pt] (0,0)--(0,-.9);
 \draw[line width=2pt] (0,-1.8)--(0,-2.85);
 \fill (0,-.9) circle (1.5pt);\fill (0,-1.8) circle (1.5pt);
 \node[left] at (0,-.9) {$-\iu A$};\node[left] at (0,-1.8) {$-\iu B$};
 \node[right] at (.12,-.45) {contact curve};
 \node[right] at (.12,-1.35) {imaginary segment};
 \node[right] at (.12,-2.35) {slit};
 \node at (2.0,-2.7) {$\Qd$};
 \node at (1.7,-3.8) {gradient coordinate};
 \end{scope}
\end{tikzpicture}
\caption{The four boundary pieces of the candidate harmonic region. The curved boundary becomes an interval in the gradient coordinate. The drawing is schematic; the elliptic map in Section~\ref{sec:elliptic} determines its shape.}\label{fig:gradient}
\end{figure}
\section{The elliptic inverse gradient map}\label{sec:elliptic}

Section~\ref{sec:geometry} identified the boundary data in the gradient plane. The spherical code potential supplies the inverse gradient map after the addition of the logarithmic term.

\subsection{The inverse gradient map}

Fix $\kappa\in(0,1)$ and put $A=\kappa K/\pi$ and $B=K/\pi$, with $K,E$ as in the introduction. Write $\avg{h}$ for the average of $h$ against the elliptic probability measure on $(0,A^2)$:
\begin{equation}\label{eq:elliptic-average}
 \avg{h}=\frac1{2\pi}\int_0^{A^2}
       \frac{h(t)\,dt}{\sqrt{t(A^2-t)(B^2-t)}}.
\end{equation}
The substitution $t=A^2\sin^2\theta$ gives $\avg{1}=1$ and $m_\kappa:=\avg{t}=B^2(1-E/K)$.

On the right half-plane let
\[
 \mathfrak p(\gradvar)=\sqrt{\gradvar^2+A^2}\sqrt{\gradvar^2+B^2},
\]
with both roots positive for $\gradvar>0$. The boundary values at $\gradvar=-\iu v$, $v>0$, have phases $1,-\iu,-1$ on the intervals cut out by $A,B$.

The derivative of the spherical code potential is
\[
 \Phi(\gradvar)=\mathfrak p(\gradvar)
             \avg{\frac{t}{A^2B^2+\gradvar^2t}}.
\]
This is the spherical branch of \cite[Definition~4.3]{DR}, with $t=A^2B^2/s^2$ in its integral over $s\in(B,\infty)$. Its real primitive $U_\kappa(\gradvar)=\Re\int_0^{\gradvar}\Phi(\zeta)\,d\zeta$ vanishes on $-\iu[0,A]$, where $\Phi$ is real.

\begin{definition}\label{def:inverse-gradient}
The inverse gradient map on $\Qd$ is
\begin{equation}\label{eq:inverse-gradient}
 \hod(\gradvar)=\frac1{2\gradvar}+\Phi(\gradvar).
\end{equation}
\end{definition}
The pole comes from the term $\tfrac12\ln|\gradvar|$ in the dual potential. It sends $\gradvar=0$ to $w=\infty$, the end of the free boundary in \eqref{eq:free-gradient}.

The spherical inversion identity of \cite[Lemma~4.5]{DR} reads
\[
 \Phi(\gradvar)+\frac{AB}{\gradvar^2}\Phi(AB/\gradvar)
 =\frac{\mathfrak p(\gradvar)}{\gradvar^2}-\frac1{2\gradvar}.
\]
Using $\mathfrak p(AB/\gradvar)=(AB/\gradvar^2)\mathfrak p(\gradvar)$ and $\avg{1}=1$ gives the second form
\begin{equation}\label{eq:inverse-second-form}
 \hod(\gradvar)=\mathfrak p(\gradvar)\avg{\frac1{\gradvar^2+t}}.
\end{equation}
The first form is continuous up to $-\iu[0,B)$ away from the pole at zero. The second is continuous up to $-\iu(A,\infty)$.

\begin{lemma}\label{lem:map-asymptotics}
Let $D_\kappa$ be the positive square root of
\[
 D_\kappa^2=A^2+B^2-2m_\kappa
           =\frac{K(2E-\kappa'^2K)}{\pi^2}.
\]
The inverse gradient map has the expansions
\[
 \hod(\gradvar)=\frac1{2\gradvar}+O(1)
 \quad(\gradvar\to0),\qquad
 \hod(\gradvar)=1+\frac{D_\kappa^2}{2\gradvar^2}+O(\gradvar^{-4})
 \quad(\gradvar\to\infty).
\]
\end{lemma}
\begin{proof}
The first expansion follows from \eqref{eq:inverse-gradient}. In \eqref{eq:inverse-second-form}, the expansion of $\mathfrak p$ contributes $(A^2+B^2)/2$ to the coefficient of $\gradvar^{-2}$, and that of the average contributes $-m_\kappa$. Positivity follows from $m_\kappa<A^2<B^2$.
\end{proof}

\subsection{The four boundary pieces}

On the positive real axis, \eqref{eq:inverse-second-form} is the average of $\sqrt{(u+A^2)(u+B^2)}/(u+t)$ with $u=\gradvar^2$. Each factor $\sqrt{(u+c)/(u+t)}$, $c=A^2,B^2$, decreases in $u$ because $t<c$. The image is the real ray from infinity to $1$. On the outer imaginary interval $\gradvar=-\iu v$, $v>B$, the integrand is the product of the factors $\sqrt{(v^2-c)/(v^2-t)}$, which increase with $v$. The image runs from $0$ to $1$.

On $0<v<A$, \eqref{eq:inverse-gradient} gives
\begin{equation}\label{eq:free-boundary-param}
 \Im\hod(-\iu v)=\frac1{2v},\qquad
 \Re\hod(-\iu v)=
 \avg{\frac{t\sqrt{(A^2-v^2)(B^2-v^2)}}{A^2B^2-v^2t}}.
\end{equation}
The integrand of the real part decreases with $v^2$. Indeed, the magnitude of the denominator's logarithmic derivative is $t/(A^2B^2-v^2t)<1/(B^2-v^2)$, which is smaller than the mean of $1/(B^2-v^2)$ and $1/(A^2-v^2)$. Thus the image is the contact curve $X=x(Y)$ for $Y>1/(2A)$. It starts at $\iu/(2A)$ and increases to
\begin{equation}\label{eq:free-asymptote}
 x(\infty)=\frac{m_\kappa}{AB}=\frac{1-E/K}{\kappa}<1,
\end{equation}
where $m_\kappa<A^2$ gives the inequality.

On $A<v<B$ both forms of $\hod(-\iu v)$ are imaginary. Put
\[
 j_v=\avg{\frac1{v^2-t}},\qquad
 h_v=\avg{\frac{t}{A^2B^2-v^2t}}.
\]
The two forms give $\Im\hod(-\iu v)=j_v/(2v(j_v+h_v))$. This decreases strictly since $j_v$ decreases and $h_v$ increases, both being positive. By continuity the image runs from $\iu/(2A)$ to $0$, with
\begin{equation}\label{eq:height-strict}
 0<\Im\hod(-\iu v)<\frac1{2v}\qquad(A<v<B).
\end{equation}

\begin{proposition}\label{prop:conformal-map-new}
The map $\hod$ is conformal from $\Qd$ onto the region $\Omega_+$ in the open first quadrant given by $X>x(Y)$, with $x(Y)=0$ below the tip. It extends to a homeomorphism of the closures on the Riemann sphere.
\end{proposition}
\begin{proof}
The four monotone boundary pieces join to form a Jordan curve $\Gamma$ on the sphere. Lemma~\ref{lem:map-asymptotics} gives the joins $\hod(0)=\infty$ and $\hod(\infty)=1$. To apply the argument principle, put $u=\gradvar^2$, in the lower half-plane. For $t<A^2<B^2$,
\[
 \arg(u+t)<\arg(u+A^2)<\arg(u+B^2)<0.
\]
Thus the integrand in \eqref{eq:inverse-second-form} has argument in $(0,\pi)$, and $\Im\hod>0$. The function $1/(\hod+\iu)$ is bounded and continuous on the closed quadrant on the sphere. It maps the boundary homeomorphically onto a bounded Jordan curve. After mapping the quadrant to the disk, the argument principle gives one preimage, counted with multiplicity, for every point inside that curve and zero outside. The image side is $\Omega_+$, since $\hod'<0$ on the real axis sends points just below it above the ray $(1,\infty)$. The interior bijection and the boundary homeomorphism together give a continuous bijection of compact closures.
\end{proof}

\subsection{Integrating the inverse gradient}

Write $\gradvar(w)$ for the inverse of $\hod$ on $\Omega_+$. The harmonic potential with boundary value $W(0)=0$ is
\[
 W(w)=-\Re\int_0^w\gradvar(u)\,du.
\]
The domain is simply connected and the inverse gradient extends continuously to $0$, so the primitive has a boundary value there. At $w=1$ the gradient has an integrable square-root singularity by Lemma~\ref{lem:map-asymptotics}, so $W$ extends continuously there as well. On the slit $W=0$, since $\gradvar$ is imaginary and $dw$ real. In $\Omega_+$, $2\partial_wW=-\gradvar(w)$.

Define the level by the value of the code potential at the end of the slit in gradient coordinates:
\begin{equation}\label{eq:level-potential}
 R_\kappa=\frac12+\frac12\ln B+U_\kappa(-\iu B)=\level(\kappa).
\end{equation}
The last equality is the spherical evaluation of \cite[Lemma~4.12]{DR} after Legendre's relation.

The Legendre transform from Lemma~\ref{lem:complex-legendre-new} and the real primitive of \eqref{eq:inverse-gradient} have the same gradient. Their difference is constant, fixed at $\gradvar=-\iu B$ where $w=0$. Hence
\[
 W(\hod(\gradvar))+\Re(\gradvar\hod(\gradvar))
 =U_\kappa(\gradvar)+\frac12\ln|\gradvar|+\frac12-R_\kappa.
\]
On the contact curve, $U_\kappa=0$ and $\gradvar=-\iu/(2Y)$ by \eqref{eq:free-boundary-param}. Thus
\begin{equation}\label{eq:smooth-contact}
 W=\phi_{R_\kappa}=-R_\kappa-\frac12\ln(2Y),
 \qquad
 2\partial_wW=2\partial_w\phi_{R_\kappa}=\frac{\iu}{2Y}.
\end{equation}
At infinity, $\gradvar w\to1/2$ and $U_\kappa(\gradvar)\to0$. The same identity gives, uniformly on the closure of $\Omega_+$,
\begin{equation}\label{eq:potential-infinity}
 W(w)=-R_\kappa-\frac12\ln|2w|+o(1).
\end{equation}
\section{The obstacle solution and its slope}\label{sec:solution}

Section~\ref{sec:elliptic} constructed a harmonic potential whose value and gradient match the height obstacle along the contact curve. The two obstacle comparisons identify the largest subharmonic minorant. Its slope comes from the gradient at the end of the slit.

\subsection{The slit obstacle solution}

Fix $\kappa$ and write $R=R_\kappa$. In the closed first quadrant let $\mathcal C_+$ be the region $Y\ge1/(2A)$ and $0\le X\le x(Y)$, with $x$ given by \eqref{eq:free-boundary-param}. This region lies in $X<1$, where $\phi_R=-R-\tfrac12\ln(2Y)$. Define $\Wc$ to be $W$ on $\Omega_+$ and $\phi_R$ on $\mathcal C_+$, and reflect it in the two coordinate axes.

\begin{theorem}\label{thm:slit-solution}
At $R=R_\kappa$, the slit obstacle solution is $W_R=\Wc$. Its contact set consists of the reflections of $\mathcal C_+$. On $\Omega_+$,
\[
 2\partial_w W_R=-\gradvar(w).
\]
\end{theorem}
\begin{proof}
The boundary values of $\gradvar$ are real on the real ray and imaginary on the segment below the tip, so $W$ extends harmonically by even reflection across those open intervals. Along the contact curve the values and normal derivatives match by \eqref{eq:smooth-contact}. Thus the distributional Laplacian of $\Wc$ is $1/(2Y^2)$ in the interior of each contact region and zero off the contact regions, away from the tips. The tips are removable by local boundedness. This gives subharmonicity.

On the imaginary axis below the tip, write $\gradvar(\iu Y)=-\iu v$. By \eqref{eq:height-strict},
\[
 \frac{d}{dY}(\phi_R-W)(\iu Y)=-\frac1{2Y}+v<0,
\]
and the difference is zero at the tip. In the strip $0<X\le1$, the difference increases strictly with $X$ wherever $W$ is harmonic, since $\phi_R$ is independent of $X$ and $\partial_XW=-\Re\gradvar<0$. Starting at the axis or the contact curve proves strict inequality there off $\mathcal C_+$. In the half-plane $X>1$ the reflected difference $W-\phi_R$ is harmonic. Its boundary values on $X=1$ are negative, with limit $-\infty$ at $w=1$. It tends uniformly to zero at infinity by \eqref{eq:potential-infinity} and $\dist(w,[-1,1])=|w-1|$ there. The maximum principle gives $W<\phi_R$ in $X>1$. Reflection gives the height comparison on the slit plane.

For the Green obstacle, $\Wc+g_\infty/2$ is subharmonic and tends to zero at the slit. It tends to $-R$ at infinity by \eqref{eq:potential-infinity} off the contact set and by the height formula on it, since $X$ stays bounded in $\mathcal C_+$. It extends subharmonically across infinity by boundedness above. The maximum principle gives $\Wc+g_\infty/2<0$, with strictness because the Laplacian is positive inside the contact regions.

Thus $\Wc$ is admissible. If $v$ is any subharmonic minorant of $\psi_R^{\rm sl}$, then $v-\Wc$ is subharmonic off the contact set. Its boundary upper limits are nonpositive on the contact set and on the slit. At infinity in this domain,
\[
 v-\Wc\le\phi_R-\Wc
 =\frac12\ln\frac{|w|}{\dist(w,[-1,1])}+o(1)\longrightarrow0.
\]
The maximum principle gives $v\le\Wc$. The strict comparisons give the stated contact set.
\end{proof}

\subsection{The maximum on an ellipse and the endpoint derivative}

\begin{theorem}\label{thm:slope-new}
For every $\kappa\in(0,1)$,
\[
 \slope(\level(\kappa))=D_\kappa-\frac12=\iota(\kappa).
\]
\end{theorem}
\begin{proof}
Write $w=\cosh(s+\iu\theta)$ for the first-quadrant arc of $E_s$. In $\Omega_+$ the derivative with respect to $\theta$ is
\[
 H_\kappa(w):=\Im\bigl(\gradvar(w)\sqrt{w^2-1}\bigr),
\]
with the branch from Lemma~\ref{lem:joukowski}. This function is harmonic. It is zero on the slit and imaginary segment, where both factors are imaginary, and on the real ray, where both are real. At $w=1$ and infinity the product tends to $D_\kappa$ and $1/2$, respectively, by Lemma~\ref{lem:map-asymptotics}. On the contact curve,
\[
 H_\kappa(w)=-\frac{\Re\sqrt{w^2-1}}{2\Im w}<0.
\]
The maximum principle gives $H_\kappa<0$ in $\Omega_+$. In the contact region the angular derivative is $-\tfrac12\cot\theta$, also negative on the open arc. The gradients match across the curve. Reflection therefore gives $\max_{E_s}W_R=W_R(\cosh s)$.

Let $F_\kappa(s)=W_R(\cosh s)+s/2$, which is zero in the limit $s\downarrow0$. At $\theta=0$ the angular second derivative is nonpositive, since this point maximizes $W_R$ on $E_s$. Harmonicity in $s+\iu\theta$ gives $F_\kappa''\ge0$. Thus $F_\kappa(s)/s$ is nondecreasing, and Lemma~\ref{lem:ellipse-slope} gives $\slope(R)=-F_\kappa'(0+)$.

On the real ray, $dW_R(\cosh s)/ds=-\gradvar(\cosh s)\sinh s$. As $s\downarrow0$, the expansion at $\gradvar=\infty$ in Lemma~\ref{lem:map-asymptotics} gives $\gradvar(\cosh s)\sinh s\to D_\kappa$, since $\sinh s\sim\sqrt{2(\cosh s-1)}$. Hence $\slope(R)=D_\kappa-\tfrac12$. Equations \eqref{eq:level-potential} and \eqref{eq:elliptic-parameters} identify $R$ and $D_\kappa-\tfrac12$.
\end{proof}
\section{Identification of the exponent and comparisons}\label{sec:consequences}

Section~\ref{sec:solution} expressed the obstacle slope in elliptic parameters. The mean triangular energy at the corresponding nome identifies the same parameters for the design exponent.

\subsection{Theta constants and the mean energy}

\begin{proof}[Proof of Theorem B]
At $\ell=\pi K'/K$ put $q=\ee^{-\ell}$. The Jacobi triple product gives $\theta_2(0,q)\theta_3(0,q)=2q^{1/4}Z(\ell)^2$. Since $\theta_3(0,q)^2=2K/\pi$ and $\theta_2(0,q)^2=2\kappa K/\pi$ \cite[Sections~20.5 and 22.2]{DLMF},
\[
 \ln Z(\ell)=\frac{\ell}{8}+\frac12\ln\frac K\pi+\frac14\ln\kappa.
\]
The complete integral satisfies $dK/d\kappa=(E-\kappa'^2K)/(\kappa\kappa'^2)$. Legendre's relation gives $d\ell/d\kappa=-\pi^2/(2\kappa\kappa'^2K^2)$. Differentiating $\ln Z$ gives
\[
 \Eng(\ell)=-\frac18+\frac{K(2E-\kappa'^2K)}{2\pi^2}
            =\frac{\iota(\kappa)(1+\iota(\kappa))}{2}.
\]
The map $\kappa\mapsto\ell$ decreases from infinity to zero, and $\Eng$ decreases from infinity to zero by Lemma~\ref{lem:energy-bijection}. Thus $\iota(\kappa)$ increases from zero to infinity. By \eqref{eq:energy-match}, $\ell(\iota(\kappa))=\pi K'/K$. Substitution into $\ln Z(\ell)+\ell\Eng(\ell)$ gives $\Rdes(\iota(\kappa))=\level(\kappa)$ by \eqref{eq:elliptic-parameters}.

The derivative of $\Eng$ is strictly negative, so $\ell(\iota)$ is differentiable. At the minimum the derivative of \eqref{eq:rate} with respect to $\ell$ vanishes, giving \( {\Rdes}'(\iota)=(\iota+\tfrac12)\ell(\iota) \).
\end{proof}

\subsection{The matching upper bound}

\begin{proposition}\label{prop:barrier-identification}
For every $\iota>0$, $\Rbar(\iota)=\Rdes(\iota)$.
\end{proposition}
\begin{proof}
Write $\iota=\iota(\kappa)$. Theorem~\ref{thm:slope-new} and Theorem B give $\slope(\Rdes(\iota))=\iota$. Given $R>\Rdes(\iota)$, choose $\iota'>\iota$ close enough that $\Rdes(\iota')<R$. Monotonicity gives $\slope(R)\ge\slope(\Rdes(\iota'))=\iota'>\iota$. This identifies the defining supremum.
\end{proof}

\begin{proof}[Proof of Theorem A]
The lower bound of Theorem~\ref{thm:lower-new} and the upper bound of Theorem~\ref{thm:barrier-new} agree by Proposition~\ref{prop:barrier-identification}. Thus $n^{-1}\ln\Ddes(\lfloor\iota n\rfloor)$ converges to $\Rdes(\iota)$ for every fixed $\iota>0$. These functions of $\iota$ are nondecreasing. On a compact interval, choose a finite partition on which $\Rdes$ has arbitrarily small oscillation between successive endpoints. The values at those endpoints bound the functions uniformly on each subinterval. This gives local uniform convergence and hence convergence for every sequence $k_n/n\to\iota>0$.
\end{proof}

\subsection{Small strength ratios}

At large $\ell$, write $q=\ee^{-\ell}$. The expansion $Z=1+q+q^3+O(q^6)$ gives $\Eng=q-q^2+O(q^3)$. Equation \eqref{eq:energy-match} gives
\[
 q=\frac\iota2+\frac34\iota^2+O(\iota^3),\qquad
 \ell(\iota)=\ln\frac2\iota-\frac32\iota+O(\iota^2).
\]
By Theorem B and $\tfrac{d}{d\iota}\HB(\iota/2)=\tfrac12\ln(1+2/\iota)$,
\[
 \frac{d}{d\iota}\bigl[\Rdes(\iota)-\HB(\iota/2)\bigr]
 =\iota\ln\frac2\iota-\iota+O\bigl(\iota^2\ln(1/\iota)\bigr).
\]
Both rates tend to zero at zero. For $\Rdes$ this follows from $\ln Z(\ell)+\ell\Eng(\ell)\to0$ as $\ell\to\infty$. Integration proves the small-strength expansion of Corollary~C.

For the strict inequality at every $\iota>0$, choose $v>\iota/2$ with $v(1+v)<\iota(1+\iota)/2$. With $d=\lfloor vn\rfloor$, the factor $1-2\cc_d/\cc_{k+1}$ in \eqref{eq:single-type-new} has a positive limit. Theorem~A then gives
\begin{equation}\label{eq:strict-polynomial}
 \Rdes(\iota)\ge\HB(v)>\HB(\iota/2).
\end{equation}

\subsection{Large strength ratios}

Let $T(x)=\sum_{m\in\ZZ}(-1)^mx^{m^2}$ for $0<x<1$. Its Jacobi product is $\prod_{m\ge1}(1-x^{2m})(1-x^{2m-1})^2$, so $0<T(x)<1$. Completing the square in the triangular energy and applying Poisson summation gives
\begin{equation}\label{eq:poisson-partition}
 Z(\ell)=\ee^{\ell/8}\sqrt{\frac\pi{2\ell}}\,T(\ee^{-2\pi^2/\ell}).
\end{equation}

\begin{proposition}\label{prop:large-correction}
Put $D=\iota+\tfrac12$ and $g_0=\tfrac12\ln(\pi\ee/8)$. For every $\iota>0$,
\[
 \Rdes(\iota)=\ln(1+2\iota)+g_0+\epsilon(\iota),
 \qquad
 \ln T(\ee^{-2\pi^2/\ell(\iota)})\le\epsilon(\iota)
                  \le\ln T(\ee^{-2\pi^2D^2})<0.
\]
As $\iota\to\infty$, $\epsilon(\iota)=-2\ee^{-2\pi^2D^2}(1+o(1))$.
\end{proposition}
\begin{proof}
Equation \eqref{eq:poisson-partition} writes the objective in \eqref{eq:rate} as
\[
 \frac12\ln\frac\pi{2\ell}+\frac{D^2\ell}{2}
       +\ln T(\ee^{-2\pi^2/\ell}).
\]
The first two terms have minimum $\ln(1+2\iota)+g_0$ at $\ell_0=D^{-2}$. Evaluating the objective at $\ell_0$ gives the upper bound. Bounding the first two terms at $\ell(\iota)$ by their minimum gives the lower bound.

At the minimizing $\ell$, differentiating the objective gives $D^2=\ell^{-1}+O(\ell^{-2}\ee^{-2\pi^2/\ell})$. Since $\ell(\iota)\to0$, the difference $\ell(\iota)^{-1}-D^2$ tends to zero. The expansion $\ln T(x)=-2x+O(x^2)$ now gives the same leading term at both bounds on $\epsilon$.
\end{proof}

To prove strict improvement over Yudin's exponent, first suppose $\ell(\iota)\le4$. Then $x=\ee^{-2\pi^2/\ell(\iota)}<1/128$ and
\[
 T(x)\ge1-\frac{2x}{1-x}>\frac{125}{127}>\sqrt{\frac8{\pi\ee}}.
\]
The lower bound on $\epsilon$ in Proposition~\ref{prop:large-correction} is therefore greater than $-g_0$. If $\ell(\iota)>4$, Lemma~\ref{lem:lattice-deficit} gives $\Eng(\ell(\iota))\le(\ee^{\ell(\iota)}-1)^{-1}<1/50$. Equation \eqref{eq:energy-match} gives $\iota<1/25$, so
\[
 \HB(\iota/2)\ge\frac\iota2\left(1+\ln\frac2\iota\right)
   >2\iota>\ln(1+2\iota).
\]
Equation \eqref{eq:strict-polynomial} completes the strict comparison. Proposition~\ref{prop:large-correction} gives the large-strength expansion in Corollary~C.

\subsection{Matched code and design parameters}

For $0<s<1$ let $F_{\rm S}(s)$ denote the asymptotic Delsarte upper exponent for spherical codes with distinct inner products at most $s$ \cite[Theorem~1.1]{DR}. By \cite[Theorem~4.8]{DR}, the threshold $s(\kappa)=(K-E)/(\kappa K)$ increases from zero to one and satisfies
\begin{equation}\label{eq:matched-rates}
 F_{\rm S}(s(\kappa))=\level(\kappa)=\Rdes(\iota(\kappa)).
\end{equation}
The threshold $s(\kappa)$ is also the limiting abscissa $x(\infty)$ of the design contact curve in \eqref{eq:free-asymptote}. Define $\iota^*(s)$ by $\iota^*(s(\kappa))=\iota(\kappa)$.

\begin{corollary}\label{cor:design-separation}
Fix $0<s<1$ and $\iota>\iota^*(s)$. For all sufficiently large $n$, every positive cubature formula of degree at least $\iota n$ has two distinct nodes with inner product greater than $s$.
\end{corollary}
\begin{proof}
Theorem~B and \eqref{eq:matched-rates} give $\Rdes(\iota)>\Rdes(\iota^*(s))=F_{\rm S}(s)$. By Theorem~A, for large $n$ the lower bound $\Ddes(\lfloor\iota n\rfloor)$ from Proposition~\ref{prop:spherical-dgs} exceeds the Delsarte code bound at $s$. Thus some pair of distinct nodes has inner product greater than $s$.
\end{proof}

\end{document}